\documentclass[11pt,reqno]{amsart}
\usepackage[T1]{fontenc}
\usepackage[utf8]{inputenc}
\usepackage{lmodern}
\usepackage{amssymb}
\usepackage{mathtools}
\usepackage[margin=1.2in]{geometry}
\usepackage{enumitem}
\usepackage[colorlinks=true,linkcolor=blue,citecolor=blue,urlcolor=blue]{hyperref}

\theoremstyle{plain}
\newtheorem{theorem}{Theorem}[section]
\newtheorem{proposition}[theorem]{Proposition}
\newtheorem{lemma}[theorem]{Lemma}
\newtheorem{corollary}[theorem]{Corollary}
\theoremstyle{definition}

\theoremstyle{remark}
\newtheorem{remark}[theorem]{Remark}
\numberwithin{equation}{section}

\newcommand{\RR}{\mathbb{R}}

\newcommand{\fg}{\mathfrak{g}}
\newcommand{\fs}{\mathfrak{s}}
\newcommand{\fr}{\mathfrak{r}}
\newcommand{\fh}{\mathfrak{h}}
\newcommand{\fa}{\mathfrak{a}}

\newcommand{\fb}{\mathfrak{b}}
\newcommand{\fu}{\mathfrak{u}}
\newcommand{\fj}{\mathfrak{j}}
\newcommand{\fz}{\mathfrak{z}}
\newcommand{\gl}{\mathfrak{gl}}
\newcommand{\slie}{\mathfrak{sl}}
\newcommand{\so}{\mathfrak{so}}
\newcommand{\heis}{\mathfrak{h}_3}
\newcommand{\affl}{\mathfrak{aff}}
\newcommand{\ip}[2]{\langle #1,#2\rangle}
\newcommand{\sh}{^{\sharp}}
\newcommand{\sta}{\circledast}
\DeclareMathOperator{\tr}{tr}
\DeclareMathOperator{\ad}{ad}
\DeclareMathOperator{\End}{End}
\DeclareMathOperator{\Hom}{Hom}

\begin{document}

\title[The solvability problem for flat pseudo-Riemannian Lie groups]{The solvability problem for flat pseudo-Riemannian Lie groups}


\author{Sofiane Bouarroudj}
\address{Division of Science and Mathematics, New York University Abu Dhabi, P.O. Box 129188, Abu Dhabi, United Arab Emirates.}
\email{sofiane.bouarroudj@nyu.edu}

\author{Hamza El Ouali}
\address{Division of Science and Mathematics, New York University Abu Dhabi, P.O. Box 129188, Abu Dhabi, United Arab Emirates.}
\email{he2317@nyu.edu }

\thanks{S. B. and H. E. O. were supported by the grant NYUAD-065}



\begin{abstract}
We settle the solvability problem for connected Lie groups carrying a flat left-invariant pseudo-Riemannian metric: such a Lie group, of signature $(p,n-p)$, is necessarily solvable if and only if $\min(p,n-p)\le 2$ or $n\le 6$. At the level of Lie algebras, a flat pseudo-Riemannian Lie algebra is a real Lie algebra with a nondegenerate symmetric bilinear form whose Levi-Civita product is flat. These were known to be solvable in index $0$ by a theorem of Milnor and in index $1$ by the work of Duncan and Ihrig, whereas a non-solvable example of signature $(4,4)$ was known. We prove that every flat pseudo-Riemannian Lie algebra of index at most two is solvable; no assumption of unimodularity, completeness or nilpotency is made. We also show that this is sharp: the seven-dimensional Lie algebra $\mathfrak{gl}_2(\mathbb{R})\ltimes\mathfrak{h}_3$ carries a flat metric of signature $(3,4)$ without being solvable, and direct sums with flat abelian Lie algebras yield non-solvable examples in every signature $(p,n-p)$ with $\min(p,n-p)\ge3$ and $n\ge7$. This answers both parts of a question of Baues. The solvability theorem is deduced from three statements which hold in every signature and which concern semisimple ideals and the action of a Levi subalgebra on invariant totally isotropic subspaces. Finally, we show that a non-solvable flat pseudo-Riemannian Lie algebra has dimension at least seven, so that the example has minimal dimension.
\end{abstract}

\maketitle

\section{Introduction}\label{sec:intro}
\subsection{Flat pseudo-Riemannian Lie algebras}
Throughout this paper, all Lie groups are assumed
to be connected and all Lie algebras are
finite-dimensional and real.

A pseudo-Riemannian Lie group is a Lie group $G$ endowed
with a left-invariant pseudo-Riemannian metric $g$.
Such a metric is entirely determined by its value at
the identity element of $G$, which defines a nondegenerate
symmetric bilinear form $\ip{\cdot}{\cdot}$ on the Lie
algebra $\fg$ of $G$. Conversely, any nondegenerate
symmetric bilinear form on $\fg$ extends uniquely to
a left-invariant pseudo-Riemannian metric on $G$.
The pair $(\fg,\ip{\cdot}{\cdot})$ is called a
\emph{pseudo-Riemannian Lie algebra}.

As for any pseudo-Riemannian manifold, there exists
a unique torsion-free connection $\nabla$ on $(G,g)$
compatible with the metric, namely its Levi-Civita
connection. Since the metric is left-invariant, the
connection $\nabla$ is also left-invariant. In particular,
if $x^+$ and $y^+$ denote the left-invariant vector
fields associated with $x,y\in\fg$, respectively, then
$\nabla_{x^+}y^+$ is again a left-invariant vector field.
This allows us to define a bilinear product on $\fg$,
called the \emph{Levi-Civita product}, by setting
$(x\cdot y)^+=\nabla_{x^+}y^+$. By the Koszul formula,
this product is characterized by
\begin{equation}\label{eq:koszul}
2\ip{x\cdot y}{z}
=\ip{[x,y]}{z}-\ip{[y,z]}{x}+\ip{[z,x]}{y},
\quad \text{ for all } x,y,z\in\fg.
\end{equation}

For every $x\in\fg$, we denote by $L_x$ the left
multiplication operator associated with $x$, that is,
$L_xy=x\cdot y$ for all $y\in\fg$. The torsion-free
condition and the compatibility of $\nabla$ with the
metric translate into the following algebraic identities:
\begin{equation}\label{eq:LC}
[x,y]=L_xy-L_yx,\qquad
\ip{L_xy}{z}+\ip{y}{L_xz}=0,
\quad \text{ for all } x,y,z\in\fg.
\end{equation}
In particular, $L_x\in\so(\fg,\ip{\cdot}{\cdot})$
for every $x\in\fg$.

The curvature tensor of $\nabla$ is also left-invariant
and is therefore determined by its value at the identity,
which is given by
\[
\mathcal{R}(x,y)=[L_x,L_y]-L_{[x,y]},
\quad \text{ for all } x,y\in\fg.
\]
Consequently, the pseudo-Riemannian metric on $G$ is
flat if and only if
\begin{equation}\label{eq:flat}
[L_x,L_y]=L_{[x,y]},\quad \text{ for all } x,y\in\fg.
\end{equation}

A pseudo-Riemannian Lie algebra
$(\fg,\ip{\cdot}{\cdot})$ is said to be \emph{flat}
if its Levi-Civita product satisfies \eqref{eq:flat}.
Equivalently, $(\fg,\ip{\cdot}{\cdot})$ is flat if
and only if the map
$L\colon\fg\to\so(\fg,\ip{\cdot}{\cdot})$,
$x\mapsto L_x$, is a homomorphism of Lie algebras.

Throughout this paper, we use the convention that
a nondegenerate symmetric bilinear form of signature
$(p,n-p)$ has $p$ negative and $n-p$ positive squares,
where $n=\dim\fg$. The integer $p$ is called the
\emph{index} of the form, while $\min(p,n-p)$ is called
its \emph{Witt index}. It follows from
\eqref{eq:koszul} that replacing $\ip{\cdot}{\cdot}$
by $-\ip{\cdot}{\cdot}$ does not change the
Levi-Civita product. Thus all our results are
invariant under the interchange of $p$ and $n-p$.

\subsection{The solvability problem: known results}
The study of flat left-invariant pseudo-Riemannian metrics
on Lie groups has received considerable attention over the
past decades. A fundamental problem in this area is to
understand how the existence of such a metric constrains
the algebraic structure of the underlying Lie group.
In particular, the relationship between the signature of
the metric and the solvability of the group plays an
important role.

In the Riemannian setting, Milnor \cite[Theorem~1.5]{Mi}
established a complete characterization of Lie groups
admitting flat left-invariant Riemannian metrics. More
precisely, a left-invariant Riemannian metric on a Lie
group $G$ is flat if and only if its Lie algebra $\fg$
splits orthogonally as $\fg=\fb\oplus\fu$, where $\fb$
is an abelian subalgebra, $\fu$ is an abelian ideal,
and $\ad_b$ is skew-symmetric for every $b\in\fb$.
In particular, every connected Lie group endowed with
a flat left-invariant Riemannian metric is solvable.

In the Lorentzian setting, the classification of flat
homogeneous space-times obtained by Duncan and Ihrig
\cite{DI1} implies that every connected Lie group
admitting a flat left-invariant Lorentzian metric is
solvable (see \cite[Example~5.7]{Ba}). The geometry and
structure of flat Lorentzian Lie groups have subsequently
been investigated by several authors; see, for instance,
\cite{ABL,AM,BBL}.

An important result, valid in arbitrary signature, was
established by Aubert and Medina \cite{AM}, who proved
that a flat left-invariant pseudo-Riemannian metric on
a connected Lie group $G$ is geodesically complete if
and only if $G$ is unimodular. In the complete case,
the universal covering group of $G$ acts simply
transitively by affine transformations on $\RR^n$,
where $n=\dim G$. By a theorem of Auslander \cite{Au},
such a group is necessarily solvable. Consequently,
every connected unimodular Lie group admitting a flat
left-invariant pseudo-Riemannian metric is solvable,
regardless of the signature of the metric
(see also \cite[Corollary~5.8]{Ba}).

From an algebraic point of view, flat torsion-free
left-invariant connections are closely related to
left-symmetric algebras, whose radical theory was
investigated by Helmstetter \cite{He}.

In index two, Duncan and Ihrig \cite{DI2} obtained
a classification of flat homogeneous pseudo-Riemannian
spaces under the assumption of translational isotropy
of their developing images. Globke \cite{Gl}
subsequently established that this assumption is
redundant in this signature.

Beyond the Riemannian and Lorentzian settings, flat
left-invariant pseudo-Riemannian metrics of index two
have been investigated by Boucetta and Lebzioui
\cite{BL2}, Lebzioui \cite{Le}, and, more
recently, by Boucetta, El Ouali and Lebzioui
\cite{BEL}. The case of index three on nilpotent
Lie groups has recently been studied by Bouarroudj
and El Ouali \cite{BE}.

Related structural questions have also been investigated
in the symplectic setting \cite{BEL1}, in the
framework of flat quasi-Frobenius Lie superalgebras
\cite{BEQ}, and in connection with pseudo-Euclidean superalgebras
\cite{BBE}.

Despite these developments, the question of whether
every connected Lie group admitting a flat left-invariant
pseudo-Riemannian metric of index two is solvable,
without any additional assumption, has remained open
to the best of our knowledge. It was raised explicitly
by Baues \cite[Question~4]{Ba}, who asked whether flat
pseudo-Riemannian Lie groups of signature $(n-2,2)$ and
of signature $(n-3,3)$ are always solvable.

On the other hand, in arbitrary signature, the existence
of a flat left-invariant pseudo-Riemannian metric does
not imply the solvability of the underlying Lie group.
Indeed, Aubert and Medina \cite{AM} showed that the
cotangent bundle of a Lie group endowed with a flat
torsion-free left-invariant connection admits a Lie
group structure carrying a flat left-invariant
pseudo-Riemannian metric of neutral signature.
Applying this construction to $\mathrm{GL}(2,\RR)$,
which carries a natural flat torsion-free left-invariant
connection induced by its realization as an open subset
of the space of real $2\times 2$ matrices, yields an
eight-dimensional non-solvable Lie group endowed with
a flat left-invariant pseudo-Riemannian metric of
signature $(4,4)$. This example was also pointed out
by Baues \cite[Example~5.8]{Ba}.

\subsection{Main results}

The purpose of this paper is to answer both parts of
the above question and, more generally, to determine
the signatures and dimensions in which non-solvable
flat pseudo-Riemannian Lie groups exist.

\begin{theorem}\label{thm:main}
Let $(\fg,\ip{\cdot}{\cdot})$ be a flat pseudo-Riemannian
Lie algebra of signature $(p,n-p)$. If
$\min(p,n-p)\leq 2$, then $\fg$ is solvable.
\end{theorem}

In view of the results recalled above, the new content
of Theorem~\ref{thm:main} concerns non-unimodular Lie
algebras of signature $(2,n-2)$, or equivalently,
geodesically incomplete flat left-invariant
pseudo-Riemannian metrics of this signature on
connected Lie groups. The nilpotent and unimodular
cases in signature $(2,n-2)$ were previously
investigated in \cite{BL2} and \cite{Le}, respectively.
Our proof is entirely algebraic and treats all
signatures satisfying $\min(p,n-p)\leq 2$ uniformly.
In particular, it provides an alternative proof of
solvability in the Lorentzian case.

The bound in Theorem~\ref{thm:main} is optimal, as
shown by the following example.

\begin{theorem}\label{thm:example}
Let $\fg_7=\gl_2(\RR)\ltimes\heis$, where $\heis$
denotes the three-dimensional Heisenberg Lie algebra.
We identify $\fg_7$ with the seven-dimensional real
vector space of triples $X=(A,a,s)$, where
$A\in\gl_2(\RR)$, $a\in\RR^2$ and $s\in\RR$,
endowed with the Lie bracket
\begin{equation}\label{eq:bracket7}
\begin{aligned}
[(A,a,s),(B,b,s')]
=\bigl(&[A,B],\,Ab-Ba,\tr(A)s'-\tr(B)s+\det(a\,|\,b)\bigr),
\end{aligned}
\end{equation}
where $\det(a\,|\,b)$ denotes the determinant of the
matrix with columns $a$ and $b$. Then the quadratic
form
\begin{equation}\label{eq:q7}
\begin{aligned}
\ip{X}{X}
={}&(A_{12}-a_2)^2+2a_2A_{22}+2a_1(A_{21}+2A_{22}-A_{11})-6sA_{21}
\end{aligned}
\end{equation}
is nondegenerate of signature $(3,4)$, and the
associated symmetric bilinear form defines a flat
pseudo-Riemannian metric on $\fg_7$.
Moreover, $\fg_7$ is neither solvable nor unimodular.
\end{theorem}

Theorem~\ref{thm:example}, together with the fact that
flat pseudo-Riemannian Lie algebras can be extended
by abelian Lie algebras endowed with arbitrary
nondegenerate symmetric bilinear forms, yields
the following corollary.

\begin{corollary}\label{cor:baues}
Every flat pseudo-Riemannian Lie algebra of signature
$(2,n-2)$ or $(n-2,2)$ is solvable. On the other hand,
for every $n\geq 7$ and every signature $(p,n-p)$
with $\min(p,n-p)\geq 3$, there exists a non-solvable
flat pseudo-Riemannian Lie algebra of dimension $n$
and signature $(p,n-p)$.
\end{corollary}

Thus the answer to the question raised by Baues is
affirmative in signature $(n-2,2)$ and negative in
signature $(n-3,3)$ for every $n\geq 7$. More generally,
Corollary~\ref{cor:baues} shows that the bound in
Theorem~\ref{thm:main} is optimal in every dimension
$n\geq 7$.

The proof of Theorem~\ref{thm:main} relies on the
following structural result, which is valid in arbitrary
signature. A subspace $U\subseteq\fg$ is said to be
\emph{invariant} if $L_xU\subseteq U$ for every
$x\in\fg$. Since the operators $L_x$ are skew-symmetric,
the orthogonal complement $U^\perp$ of an invariant
subspace $U$ is also invariant. Consequently, $L$
induces representations of $\fg$ on $U$ and, when
$U$ is totally isotropic, on the quotient $U^\perp/U$.

\begin{theorem}\label{thm:structure}
Let $(\fg,\ip{\cdot}{\cdot})$ be a flat pseudo-Riemannian
Lie algebra of signature $(p,n-p)$, and let $\fs$ be
a Levi subalgebra of $\fg$.
\begin{enumerate}[label=\textup{(\alph*)}]

\item\label{it:ideal}
The Lie algebra $\fg$ has no nonzero semisimple ideal.

\item\label{it:trivial}
Let $U$ be an invariant totally isotropic subspace of
maximal dimension $k$. If $\fs\neq 0$ and $\fs$ acts
trivially on $U$, then
$1\leq k\leq\min(p,n-p)-2$.

\item\label{it:plane}
Let $U$ be an invariant totally isotropic subspace of
dimension two on which $\fs$ acts nontrivially.
Then there exists a unique simple ideal $\fs_0$ of
$\fs$ acting nontrivially on $U$. Moreover,
$\fs_0\cong\slie_2(\RR)$ and $\fs_0$ also acts
nontrivially on $U^\perp/U$. In particular,
$\min(p,n-p)\geq 3$.

\end{enumerate}
\end{theorem}

The example constructed in Theorem~\ref{thm:example}
shows that the lower bound in
Theorem~\ref{thm:structure}\ref{it:plane} is optimal.
Indeed, in this example there exists an invariant
totally isotropic plane $U$ such that $U^\perp/U$
is isometric to $\slie_2(\RR)$ endowed with a
Lorentzian form, and the Levi subalgebra
$\slie_2(\RR)\subset\gl_2(\RR)$ acts on this quotient
by the adjoint representation
(see Remark~\ref{rem:position}).
Such a configuration cannot occur when
$\min(p,n-p)=2$, since the quotient $U^\perp/U$
is then definite and $\slie_2(\RR)$ admits no
nontrivial representation by skew-symmetric
endomorphisms of a definite vector space.

Finally, we establish that the example constructed
in Theorem~\ref{thm:example} has the smallest possible
dimension.

\begin{proposition}\label{prop:dim6}
Every flat pseudo-Riemannian Lie algebra of dimension
at most six is solvable.
\end{proposition}

Combining Corollary~\ref{cor:baues} and
Proposition~\ref{prop:dim6}, we obtain a complete
answer to the existence problem for non-solvable
Lie groups admitting flat left-invariant
pseudo-Riemannian metrics.

\begin{corollary}\label{cor:existence}
Let $p$ and $q$ be nonnegative integers.
There exists a connected non-solvable Lie group
admitting a flat left-invariant pseudo-Riemannian
metric of signature $(p,q)$ if and only if
\[
p+q\geq 7
\qquad\text{and}\qquad
\min(p,q)\geq 3.
\]
\end{corollary}

\section{Preliminaries}\label{sec:prelim}
Throughout Sections \ref{sec:prelim}--\ref{sec:proofs}, $(\fg,\ip{\cdot}{\cdot})$ denotes a flat pseudo-Riemannian Lie algebra of dimension $n$ and signature $(p,n-p)$. We write $V$ for the vector space underlying $\fg$, equipped with $\ip{\cdot}{\cdot}$, when we regard its elements as vectors on which the operators $L_x$ act. By \eqref{eq:LC} and \eqref{eq:flat}, $L\colon\fg\to\so(V)$ is a representation of $\fg$ by skew-symmetric endomorphisms. We denote by $\fr$ the radical of $\fg$; a Levi subalgebra is a semisimple subalgebra $\fs$ with $\fg=\fs\ltimes\fr$. For the Levi decomposition, Weyl's theorem on complete reducibility and the first Whitehead lemma we refer to \cite[Chapter~III]{Ja}.

\subsection{The affine representation}
Let $\so(V)\ltimes V$ be the Lie algebra of infinitesimal affine isometries of $V$, with bracket
\begin{equation}\label{eq:affbracket}
[(A,a),(B,b)]=([A,B],\,Ab-Ba).
\end{equation}

\begin{lemma}\label{lem:affine}
For $v\in V$ define $\tau_v\colon\fg\to V$ by $\tau_v(x)=x-L_xv$. Then
\begin{equation}\label{eq:cocycle}
\tau_v([x,y])=L_x\tau_v(y)-L_y\tau_v(x)\quad \text{ for all } x,y\in\fg,
\end{equation}
that is, $x\mapsto(L_x,\tau_v(x))$ is a homomorphism of Lie algebras $\fg\to\so(V)\ltimes V$. Moreover
\begin{equation}\label{eq:identity}
x=L_xv+\tau_v(x)\quad \text{ for all }x\in\fg .
\end{equation}
\end{lemma}

\begin{proof}
By \eqref{eq:LC} and \eqref{eq:flat}, \[
\tau_v([x,y])=L_xy-L_yx-L_xL_yv+L_yL_xv=L_x(y-L_yv)-L_y(x-L_xv).
\]
The second assertion is the definition of $\tau_v$.
\end{proof}

\begin{lemma}\label{lem:whitehead}
Let $\fa\subseteq\fg$ be a semisimple subalgebra. Then there is a vector $u\in V$ such that $x=L_xu$ for all $x\in\fa$. For such a vector, $\tau=\tau_u$ vanishes on $\fa$ and
\begin{equation}\label{eq:equiv}
\tau([x,y])=L_x\tau(y)\quad \text{ for all } x\in\fa,\ y\in\fg.
\end{equation}
\end{lemma}

\begin{proof}
By the first identity in \eqref{eq:LC}, the inclusion $\iota:\mathfrak a\to V$ is a $1$-cocycle of $\fa$ with values in the $\fa$-module $(V,L|_{\fa})$. Since $\fa$ is semisimple,
the first Whitehead lemma gives $H^1(\fa,V)=0$.
Consequently, $\iota$ is a $1$-coboundary, so there exists
$u\in V$ such that
\[
x=L_xu\quad \text{ for all } x\in\fa.
\]
For such a vector $u$, we have $\tau(x)=x-L_xu=0$ for
every $x\in\fa$. Hence, by \eqref{eq:cocycle},
\[
\tau([x,y])
=L_x\tau(y)-L_y\tau(x)
=L_x\tau(y)
\quad \text{ for all } x\in\fa,\ y\in\fg,
\]
which completes the proof.
\end{proof}


\begin{lemma}\label{lem:invariant}
Let $W\subseteq V$ be an invariant subspace. Then $W^\perp$ is invariant, and $W$ is a Lie subalgebra of $\fg$.
\end{lemma}

\begin{proof}
The first assertion holds because the operators $L_x$ are skew-symmetric, the second because $[x,y]=L_xy-L_yx\in W$ for $x,y\in W$.
\end{proof}


The following lemma is a classical consequence of the
structure theory of completely reducible linear Lie algebras
(see \cite[Proposition~7, p.~97]{Ch} and
\cite[\S~7, p.~68]{Iw}).

\begin{lemma}\label{lem:radical}
Let $\mathfrak l$ be a finite-dimensional real Lie algebra
with radical $\mathfrak n$, and let
$\varphi:\mathfrak l\to\mathfrak{gl}(Y)$
be a completely reducible representation on a
finite-dimensional real vector space $Y$.
Then $\varphi([\mathfrak l,\mathfrak n])=0$.
\end{lemma}


\subsection{Invariant totally isotropic subspaces}\label{subsec:witt}

Let $\mathfrak a$ be a finite-dimensional Lie algebra,
let $V$ be a finite-dimensional vector space, and let
$\rho:\mathfrak a\to\mathfrak{gl}(V)$ be a representation.
Recall that $\rho$ is completely reducible if and only
if every $\rho(\mathfrak a)$-invariant subspace of $V$
admits a $\rho(\mathfrak a)$-invariant complement in $V$,
or, equivalently, if $V$ is a direct sum of irreducible
$\mathfrak a$-modules. By Weyl's complete reducibility theorem, if $\fa$ is
semisimple, then $\rho$ is completely reducible.
In particular, if $\fa$ is semisimple and $U$ is a
$\rho(\fa)$-invariant subspace of $V$, then there exists
a $\rho(\fa)$-invariant subspace $W$ of $V$ such that
\[
V=U\oplus W.
\]
We shall repeatedly use this fact in what follows.
\begin{lemma}\label{lem:witt}
Let $U\subseteq V$ be an invariant totally isotropic subspace of dimension $k$, and let $\fa\subseteq\fg$ be a semisimple subalgebra.
\begin{enumerate}[label=\textup{(\alph*)}]
\item $U^\perp$ is invariant, $k\le\min(p,n-p)$, and the form induced on $U^\perp/U$ is nondegenerate of signature $(p-k,n-p-k)$.
\item There are $L(\fa)$-invariant subspaces $E$ and $U'$ of $V$ such that
\[
U^\perp=U\oplus E,\qquad V=U\oplus E\oplus U',
\]
$U'$ is totally isotropic, and $E$ is orthogonal to $U\oplus U'$.
\end{enumerate}
\end{lemma}

\begin{proof}
(a) $U^\perp$ is invariant by Lemma~\ref{lem:invariant}. The radical of the restriction of the form to $U^\perp$ is $U^\perp\cap U^{\perp\perp}=U$, so the induced form on $U^\perp/U$ is nondegenerate. Choose a totally isotropic subspace $U''$ of dimension $k$ such that $U\oplus U''$ is nondegenerate. Then $U\oplus U''$ has signature $(k,k)$ and $U^\perp=U\oplus(U\oplus U'')^\perp$, which gives the signature of $U^\perp/U$ and the bound on $k$.

(b) By Weyl's theorem there is an $L(\fa)$-invariant complement $E$ of $U$ in $U^\perp$. The projection $E\to U^\perp/U$ is an isometry, so $E$ is nondegenerate and $V=E\oplus E^\perp$, where $E^\perp$ is $L(\fa)$-invariant, has dimension $2k$ and contains $U$. Again by Weyl's theorem there is an $L(\fa)$-invariant complement $U''$ of $U$ in $E^\perp$. If $u\in U$ is orthogonal to $U''$, then $u$ is orthogonal to $U\oplus U''=E^\perp$ and to $E$, hence $u=0$; thus the pairing $U\times U''\to\RR$ is nondegenerate. Consequently, there exists a unique linear map
$\sigma\colon U''\to U$ such that
$\ip{\sigma(d)}{d'}=-\frac12\ip{d}{d'}$ for all
$d,d'\in U''$. For any $x\in\fa$ and $d,d'\in U''$,
the skew-symmetry of $L_x$ yields
\[
\ip{\sigma(L_xd)}{d'}
=-\frac12\ip{L_xd}{d'}
=\frac12\ip{d}{L_xd'}
=-\ip{\sigma(d)}{L_xd'}
=\ip{L_x\sigma(d)}{d'}.
\]
By the nondegeneracy of the pairing between $U$ and $U''$,
we obtain $\sigma(L_xd)=L_x\sigma(d)$. It follows that
the subspace $U'=\{d+\sigma(d):d\in U''\}$ is
$L(\fa)$-invariant. Moreover, by the definition of $\sigma$
and the fact that $U$ is totally isotropic, it is clear
that $U'$ is totally isotropic. Since $U'$ is the graph
of $\sigma$ with respect to the decomposition
$E^\perp=U\oplus U''$, we have $E^\perp=U\oplus U'$.
Therefore,
\[
V=U\oplus E\oplus U',
\qquad E\perp(U\oplus U'),
\]
which completes the proof.

\end{proof}

In the situation of Lemma~\ref{lem:witt} we use the following notation. We identify $U'$ with the dual space $U^*$ by means of the pairing, and we write the elements of $V=U\oplus E\oplus U^*$ as triples $(u,e,w)$; then
\begin{equation}\label{eq:wittform}
\ip{(u,e,w)}{(u',e',w')}=w(u')+w'(u)+\ip{e}{e'} .
\end{equation}
We denote by $P\colon\fg\to\gl(U)$ the representation $P_x=L_x|_U$, by $\pi\colon U^\perp\to E$ the projection along $U$, and we put $A_x=\pi\circ L_x|_E$ for $x\in\fg$. Since $\pi$ induces an isometry $U^\perp/U\to E$, the map $A\colon\fg\to\so(E)$ is a representation, equivalent to the representation of $\fg$ on $U^\perp/U$, and
\begin{equation}\label{eq:pi}
\pi(L_xy)=A_x\pi(y)\quad \text{ for all } x\in\fg,\ y\in U^\perp.
\end{equation}
As $U$ and $U^\perp=U\oplus E$ are invariant and $L_x$ is skew-symmetric for the form \eqref{eq:wittform}, every $L_x$ has the block form 
\begin{equation}\label{eq:blocks}
L_x=\begin{pmatrix}P_x&-B_x^{\top}&C_x\\ 0&A_x&B_x\\ 0&0&-P_x^*\end{pmatrix}\quad \text{ for all } x\in\fg,
\end{equation}
where $B_x\colon U^*\to E$ is linear, $B_x^\top\colon E\to U$ is defined by $w(B_x^\top e)=\ip{B_xw}{e}$, $P_x^*\colon U^*\to U^*$ is the dual map $w\mapsto w\circ P_x$, and $C_x\colon U^*\to U$ satisfies $w'(C_xw)+w(C_xw')=0$. For $x\in\fa$ the subspaces $E$ and $U^*$ are $L_x$-invariant, so
\begin{equation}\label{eq:blocksa}
B_x=0,\qquad C_x=0,\qquad L_x=\begin{pmatrix}P_x&0&0\\ 0&A_x&0\\ 0&0&-P_x^*\end{pmatrix}\quad \text{ for all } x\in\fa.
\end{equation}

\begin{lemma}\label{lem:maximal}
In the situation of Lemma~\ref{lem:witt}, suppose that $U$ has maximal dimension among the invariant totally isotropic subspaces of $V$. Then the $\fg$-module $U^\perp/U$ is completely reducible, and
\begin{equation}\label{eq:Arad}
A_{[x,y]}=[A_x,A_y]=0\quad \text{ for all } x\in\fg,\ y\in\fr.
\end{equation}
\end{lemma}


\begin{proof}
Let $q\colon U^\perp\to U^\perp/U$ be the canonical
projection. If $Z$ is an invariant totally isotropic
subspace of $U^\perp/U$, then $q^{-1}(Z)$ is an invariant
totally isotropic subspace of $V$ of dimension
$k+\dim Z$. By the maximality of $k$, we must have $Z=0$.

Now, for any invariant subspace $Y$ of $U^\perp/U$,
the subspace $Y\cap Y^\perp$ is invariant and totally
isotropic, hence zero. Thus $Y$ is nondegenerate and
$U^\perp/U=Y\oplus Y^\perp$, with $Y^\perp$ invariant.
This proves that $U^\perp/U$ is completely reducible.
Since $A$ is equivalent to the induced representation
on $U^\perp/U$, it is also completely reducible.
The identity \eqref{eq:Arad} then follows from
Lemma~\ref{lem:radical}.
\end{proof}
\section{Semisimple ideals}\label{sec:ideals}
\begin{lemma}\label{lem:splitting}
Let $\fa$ be a semisimple real Lie algebra and let $\varphi\colon\fa\to\gl(Y)$ be a representation on a finite-dimensional real vector space $Y$. Put
\[
Y_0=\{w\in Y:\varphi(x)w=0\text{ for all }x\in\fa\},\qquad Y_1=\sum_{x\in\fa}\varphi(x)(Y).
\]
Then $Y=Y_0\oplus Y_1$. If moreover $Y$ carries a nondegenerate symmetric bilinear form for which all $\varphi(x)$ are skew-symmetric, then $Y_0=Y_1^\perp$; in particular $Y_0$ and $Y_1$ are nondegenerate.
\end{lemma}

\begin{proof}
Both $Y_0$ and $Y_1$ are invariant subspaces. By Weyl's theorem, every invariant subspace of $Y$ has an invariant complement.

Let $C$ be an invariant complement of $Y_0$. For $x\in\fa$ we have $\varphi(x)(Y)=\varphi(x)(C)\subseteq C$, because $\varphi(x)$ vanishes on $Y_0$ and preserves $C$. Hence $Y_1\subseteq C$, and $Y_0\cap Y_1=0$.

Let $D$ be an invariant complement of $Y_1$. For $d\in D$ and $x\in\fa$ the vector $\varphi(x)d$ belongs to $D$, since $D$ is invariant, and to $Y_1$, by the definition of $Y_1$; hence $\varphi(x)d=0$. Thus $D\subseteq Y_0$ and $Y=Y_1+D\subseteq Y_1+Y_0$.

Suppose now that the operators $\varphi(x)$ are skew-symmetric. A vector $w\in Y$ is orthogonal to $Y_1$ if and only if $\ip{\varphi(x)w}{w'}=-\ip{w}{\varphi(x)w'}=0$ for all $x\in\fa$ and $w'\in Y$, that is, if and only if $w\in Y_0$. Hence $Y_0=Y_1^\perp$, and $Y_0\cap Y_0^\perp=Y_0\cap Y_1=0$.
\end{proof}
\begin{proposition}\label{prop:ideal}
A flat pseudo-Riemannian Lie algebra has no nonzero semisimple ideal.
\end{proposition}
%
%

\begin{proof}
Let $\fj$ be a semisimple ideal of $\fg$ and let $\fz$
be its centralizer in $\fg$. Since every derivation of
$\fj$ is inner, for each $y\in\fg$ there exists $x\in\fj$
such that $\ad_y|_{\fj}=\ad_x|_{\fj}$, so that $y-x\in\fz$.
Moreover, $\fj\cap\fz=Z(\fj)=0$. Hence $\fg=\fj\oplus\fz$.

By Lemma~\ref{lem:whitehead}, there exists $v\in V$
such that $x=L_xv$ for all $x\in\fj$. Set $\tau=\tau_v$
and put
\[
V_0=\bigcap_{x\in\fj}\ker L_x,
\qquad
V_1=\sum_{x\in\fj}L_x(V).
\]
By Lemma~\ref{lem:splitting}, we have the orthogonal
decomposition $V=V_0\oplus V_1$. Since $[\fj,\fz]=0$,
it follows from \eqref{eq:flat} that $L(\fz)$ commutes
with $L(\fj)$ and hence preserves both $V_0$ and $V_1$.
Thus $V_0$ and $V_1$ are $L(\fg)$-invariant. Moreover, $\tau(\fj)=0$ and, by \eqref{eq:equiv},
$
L_x\tau(y)=\tau([x,y])=0,$
for all $x\in\fj,\ y\in\fz$. Consequently, $\tau(\fz)\subseteq V_0$, and hence
$\tau(\fg)\subseteq V_0$.

Write $v=v_0+v_1$ with $v_i\in V_i$. By
\eqref{eq:identity}, the invariance of $V_0$ and its
orthogonality to $V_1$, we have, for every $x\in\fg$,
\[
\ip{x}{v_1}
=\ip{L_xv_0+L_xv_1+\tau(x)}{v_1}
=\ip{L_xv_1}{v_1}=0.
\]
Since $\langle\cdot,\cdot\rangle$ is nondegenerate,
we obtain  $v_1=0$. Hence $v\in V_0$, and therefore
$x=L_xv=0$ for all $x\in\fj$. This proves that $\fj=0$.
\end{proof}

\section{Levi subalgebras acting trivially on a maximal isotropic subspace}\label{sec:trivial}
Throughout this section, $U$ is an invariant totally
isotropic subspace of maximal dimension $k$ among all
invariant totally isotropic subspaces of $V$, and $\fs$
is a Levi subalgebra of $\fg$ acting trivially on $U$,
i.e., $P(\fs)=0$. By Lemma~\ref{lem:whitehead}, there exists $v\in V$
such that $x=L_xv$ for all $x\in\fs$. We apply
Lemma~\ref{lem:witt} with $\fa=\fs$ and use the notation
of Section~\ref{subsec:witt}. Write $v=u_0+e_0+w_0$,
where $u_0\in U$, $e_0\in E$ and $w_0\in U^*$, and put
\[
E_0=\bigcap_{x\in\fs}\ker A_x,
\qquad
W=\sum_{x\in\fs}A_x(E).
\]
By Lemma~\ref{lem:splitting}, we have the orthogonal
decomposition $E=E_0\oplus W$. Moreover, by
\eqref{eq:Arad}, $A(\fr)$ commutes with $A(\fs)$ and
therefore preserves both $E_0$ and $W$. Consequently,
$E_0$ and $W$ are $A(\fg)$-invariant.

Put $\fh=U^\perp$. By Lemmas~\ref{lem:witt} and
\ref{lem:invariant}, $\fh$ is a subalgebra of $\fg$.
Since $P(\fs)=0$, it follows from \eqref{eq:blocksa} that
$L_x$ vanishes on $U$ and $U^*$ for every $x\in\fs$.
Thus
\begin{equation}\label{eq:sinE}
x=L_xv=L_x(u_0+e_0+w_0)=A_xe_0\in E
\quad \text{ for all }x\in\fs.
\end{equation}
In particular, $\fs\subseteq\fh$. Setting
$\fr_0=\fh\cap\fr$, we have
\[
[\fs,\fr_0]\subseteq\fh\cap\fr=\fr_0.
\]
Hence $M=[\fs,\fr_0]$ is contained in $U^\perp$,
and we may define $T=\pi(M)\subseteq E$.

\begin{proposition}\label{prop:trivial}
With the above notation, the following assertions hold.
\begin{enumerate}[label=\textup{(\alph*)}]
\item $\fh$ is a subalgebra of $\fg$ containing $\fs$,
and $\fh=\fs\ltimes\fr_0$.

\item $T$ is contained in $W$ and is $A(\fh)$-invariant.

\item If $k=0$, or if $E$ contains no totally isotropic
plane, then $T$ is nondegenerate.

\item If $T$ is nondegenerate, then $\fs=0$.
\end{enumerate}
\end{proposition}
\begin{proof}
\textup{(a)} As observed above, $\fh$ is a subalgebra of
$\fg$ containing $\fs$. Since $\fg=\fs\ltimes\fr$ and
$\fr_0=\fh\cap\fr$, we obtain $\fh=\fs\ltimes\fr_0$.

\textup{(b)} By \eqref{eq:pi} and \eqref{eq:LC}, we have
$\pi([x,y])=A_x\pi(y)-A_y\pi(x)$ for all $x,y\in\fh$.
Define $\beta\colon\fh\to E$ by $\beta(x)=\pi(x)-A_xe_0$.
Since $A$ is a representation, we have
\begin{equation}\label{eq:beta}
\beta([x,y])=A_x\beta(y)-A_y\beta(x)
\quad \text{ for all } x,y\in\fh.
\end{equation}
Moreover, $\beta(\fs)=0$ by \eqref{eq:sinE}, and hence
\begin{equation}\label{eq:betaequiv}
\beta([x,y])=A_x\beta(y)
\quad \text{ for all } x\in\fs,\ y\in\fh.
\end{equation}
Applying Lemma~\ref{lem:splitting} to the adjoint
representation of $\fs$ on $\fr_0$, we obtain
$\fr_0=\fr_0^{\fs}\oplus M$, where $\fr_0^{\fs}$ is the
centralizer of $\fs$ in $\fr_0$. By \eqref{eq:betaequiv},
we have $\beta(\fr_0^{\fs})\subseteq E_0$ and
$\beta(M)\subseteq W$, with $\beta(M)$ being
$A(\fs)$-invariant. Since $M\subseteq[\fs,\fr]$,
\eqref{eq:Arad} yields $A(M)=0$. Thus
$T=\pi(M)=\beta(M)\subseteq W$ is $A(\fs)$-invariant,
and $\beta(\fr_0)\subseteq E_0\oplus T$.
For any $y\in\fr_0$ and $z\in M$, it follows from
\eqref{eq:beta} that
\[
A_y\beta(z)=\beta([y,z])
\in(E_0\oplus T)\cap W=T,
\]
where we have used the $A(\fg)$-invariance of $W$.
Consequently, $T$ is $A(\fr_0)$-invariant, and hence
$A(\fh)$-invariant.

\textup{(c)} The subspace $T_0=T\cap T^\perp$ is totally
isotropic, $A(\fh)$-invariant and contained in $W$.
If $k=0$, then $U=0$, $\fh=\fg$, $E=V$ and $A=L$,
so $T_0=0$ by the maximality of $U$.
If $E$ contains no totally isotropic plane, then
$\dim T_0\leq 1$. By semisimplicity, $\fs$ acts trivially
on $T_0$, and hence $T_0\subseteq E_0\cap W=0$.
In either case, $T$ is nondegenerate.

\textup{(d)} Suppose that $T$ is nondegenerate and put
$C=W\cap T^\perp$. Then $E=E_0\oplus T\oplus C$ is an
orthogonal decomposition into $A(\fh)$-invariant
nondegenerate subspaces. Let $e_C$ be the component
of $e_0$ in $C$. Since $\beta(\fh)\subseteq E_0\oplus T$,
the component of $\pi(x)=A_xe_0+\beta(x)$ in $C$ is
$A_xe_C$ for every $x\in\fh$. As $\pi(\fh)=E$, we obtain
\[
C=\{A_xe_C:x\in\fh\}.
\]
By the skew-symmetry of $A_x$, we have
$\ip{A_xe_C}{e_C}=0$ for every $x\in\fh$. Hence
$e_C$ is orthogonal to $C$, and the nondegeneracy of
$C$ implies that $e_C=0$. Consequently, $C=0$ and $T=W$.

Now, by \eqref{eq:sinE}, for every $x\in\fs$ we have
$\pi(x)=x=A_xe_0\in W=T=\pi(M)$. Thus there exists
$z_x\in M$ such that $u_x:=x-z_x\in U$.
Since $P$ is a representation and $P(\fs)=0$, we have
$P(M)=0$, and hence $P_{u_x}=P_x-P_{z_x}=0$.
Consequently, for any $x,y\in\fs$,
\[
[u_x,u_y]=L_{u_x}u_y-L_{u_y}u_x=0.
\]
On the other hand, since $z_x,z_y\in\fr$, we have
$[u_x,u_y]\equiv[x,y]\pmod{\fr}$, so
$[x,y]\in\fs\cap\fr=0$. Thus $\fs$ is abelian and
semisimple, and hence $\fs=0$.
\end{proof}

\section{Invariant totally isotropic planes}\label{sec:plane}
\begin{proposition}\label{prop:plane}
Let $U\subseteq V$ be an invariant totally isotropic subspace of dimension two, and let $\fs$ be a Levi subalgebra of $\fg$ with $P(\fs)\ne0$. Then $P(\fs)=\slie(U)$, there is a unique simple ideal $\fs_0$ of $\fs$ with $P(\fs_0)\neq 0$, the map $P\colon\fs_0\to\slie(U)$ is an isomorphism, and $\fs_0$ acts nontrivially on $U^\perp/U$.
\end{proposition}
The rest of this section is devoted to the proof of
Proposition~\ref{prop:plane}. Since $\fs=[\fs,\fs]$
and the trace of a commutator is zero, we have
$P(\fs)\subseteq\slie(U)$. Moreover, $P(\fs)$ is a
nonzero semisimple Lie algebra. Since every nonzero
semisimple Lie algebra has dimension at least three
and $\dim\slie(U)=3$, we obtain $P(\fs)=\slie(U)$.
The kernel of $P|_{\fs}$ is an ideal of $\fs$ and
therefore admits a complementary ideal $\fs_0$.
The restriction $P|_{\fs_0}$ is an isomorphism onto
the simple Lie algebra $\slie(U)$. In particular,
$\fs_0$ is simple, and it is the unique simple ideal
of $\fs$ on which $P$ does not vanish.
This proves all assertions except the last one.

Suppose, to the contrary, that $\fs_0$ acts trivially
on $U^\perp/U$, that is, $A(\fs_0)=0$.
By Lemma~\ref{lem:whitehead}, there exists $v\in V$
such that $x=L_xv$ for all $x\in\fs$. We apply
Lemma~\ref{lem:witt} with $\fa=\fs$ and use the notation
of Section~\ref{subsec:witt}. In particular, we write
$v=(u_0,e_0,w_0)$ and set $\tau=\tau_v$. By
\eqref{eq:blocksa} and our assumption, we have
\begin{equation}\label{eq:s0blocks}
L_x(u,e,w)=(P_xu,0,-P_x^*w)
\quad \text{ for all }x\in\fs_0.
\end{equation}

Fix a nonzero alternating bilinear form $\omega$ on
$U$, which is necessarily nondegenerate since
$\dim U=2$, and let $J\colon U\to U^*$ be the
isomorphism defined by $J(a)=\omega(a,\cdot)$.
Recall that, in dimension two, every endomorphism
$D$ of $U$ satisfies
\[
\omega(Da,b)+\omega(a,Db)
=\operatorname{tr}(D)\omega(a,b)
\quad\text{for all }a,b\in U.
\]
Consequently, $\slie(U)=\mathfrak{sp}(U,\omega)$.
Since $P_x\in\slie(U)$ for every $x\in\fs_0$, we have
$J\circ P_x=-P_x^*\circ J$. Thus $J$ is an isomorphism
of $\fs_0$-modules between $U$ and $U^*$.

Put $F=U\oplus U^*$, a four-dimensional nondegenerate
subspace of $V$ orthogonal to $E$. Since
$P(\fs_0)=\slie(U)$, the $\fs_0$-module $U$ is
irreducible. Moreover, every $\fs_0$-equivariant
endomorphism of $U$ is a scalar multiple of the
identity. Indeed, such an endomorphism commutes with
$\slie(U)$ and hence with
$\gl(U)=\slie(U)\oplus\RR\,\mathrm{Id}_U$.
Since $U$ and $U^*$ are nontrivial irreducible
$\fs_0$-modules, it follows from \eqref{eq:s0blocks}
that
\begin{equation}\label{eq:EF}
E=\{y\in V:L_xy=0\text{ for all }x\in\fs_0\}.
\end{equation}

\subsection*{Step 1: The position of $\fs_0$ in $V$}
Let $v_F=(u_0,0,w_0)$ be the component of $v$ in $F$.
By \eqref{eq:s0blocks}, for every $x\in\fs_0$ we have
$x=L_xv=L_xv_F\in F$. Moreover, the skew-symmetry of
$L_x$ gives $\ip{x}{v_F}=\ip{L_xv_F}{v_F}=0$.
Hence $\fs_0\subseteq F\cap v_F^\perp$.

Since $\fs_0\neq 0$, we necessarily have $v_F\neq 0$.
The nondegeneracy of $F$ therefore implies that
$\dim(F\cap v_F^\perp)=3$. As $\dim\fs_0=3$, we obtain
\begin{equation}\label{eq:s0position}
\fs_0=F\cap v_F^\perp
\end{equation}
as subspaces of $\fg=V$.

\subsection*{Step 2: Nontrivial $\fs_0$-submodules
of the radical}

Let $R\subseteq\fr$ be a nontrivial irreducible
$\fs_0$-submodule with respect to the adjoint
representation. We claim that there exist an
isomorphism of $\fs_0$-modules $U\to R$, $a\mapsto r_a$,
a vector $q\in E$ and scalars $c,d\in\RR$ such that
\begin{equation}\label{eq:ra}
\begin{aligned}
L_{r_a}(u,e,w)&=
\bigl(-\ip{q}{e}\,a,w(a)q,0\bigr),\quad\text{ and }\quad
\tau(r_a)=(ca,0,dJ(a)),
\end{aligned}
\quad \text{ for all } a\in U.
\end{equation}

First, we show that $P(\fr)$ consists of scalar
operators. Since $P(\fr)$ is a solvable ideal of
$P(\fg)$ and $P(\fg)$ contains $\slie(U)$, the
intersection $P(\fr)\cap\slie(U)$ is a solvable
ideal of the simple Lie algebra $\slie(U)$, and
hence is zero. For any $x\in\fs_0$ and $y\in\fr$,
the commutator $[P_x,P_y]=P_{[x,y]}$ belongs to
$P(\fr)\cap\slie(U)$ and therefore vanishes.
Thus $P_y$ commutes with $\slie(U)$ and is a scalar
multiple of $\mathrm{Id}_U$.

Now let $x\in\fs_0$ and $y\in\fr$. Comparing the
corresponding blocks in the identity
$L_{[x,y]}=[L_x,L_y]$, using \eqref{eq:blocks},
\eqref{eq:s0blocks} and \eqref{eq:equiv}, we obtain
\begin{equation}\label{eq:blockrel}
\begin{aligned}
P_{[x,y]}&=0, & A_{[x,y]}&=0, &
B_{[x,y]}&=B_y\circ P_x^*,&
C_{[x,y]}&=P_xC_y+C_yP_x^*, &
\tau([x,y])&=L_x\tau(y). 
\end{aligned}
\end{equation}
The space of linear maps $C\colon U^*\to U$ satisfying
$w'(Cw)+w(Cw')=0$ for all $w,w'\in U^*$ is naturally
identified with $\Lambda^2U$. Since $\dim U=2$,
this space is one-dimensional and is spanned by
$J^{-1}$. Moreover, the identity
$J\circ P_x=-P_x^*\circ J$ yields
$P_xJ^{-1}+J^{-1}P_x^*=0$. Consequently,
$C_{[x,y]}=0$.

Since $R$ is nontrivial and irreducible, we have
$R=[\fs_0,R]$. It therefore follows from
\eqref{eq:blockrel} and \eqref{eq:s0blocks} that
$P_y=A_y=C_y=0$ and $\tau(y)\in F$ for every $y\in R$.

For $y\in R$, denote by $\Phi_1(y)\in U$ and
$\Phi_2(y)\in U^*$ the components of $\tau(y)$.
For each $\mu\in E^*$, define $\Phi_\mu(y)\in U$
by the identity
$w(\Phi_\mu(y))=\mu(B_yw)$ for all $w\in U^*$.
Such a vector exists and is unique by the canonical
identification $U^{**}\simeq U$. By
\eqref{eq:blockrel}, we have
\[
\begin{aligned}
\Phi_1([x,y])=P_x\Phi_1(y),\quad
\Phi_2([x,y])=-P_x^*\Phi_2(y),\quad
\Phi_\mu([x,y])=P_x\Phi_\mu(y),
\end{aligned}
\quad \text{ for all } x\in\fs_0,\ y\in R.
\]
In particular, the last identity follows from
\[
w(\Phi_\mu([x,y]))
=\mu(B_yP_x^*w)
=w(P_x\Phi_\mu(y)).
\]
Thus $\Phi_1,\Phi_\mu\colon R\to U$ and
$\Phi_2\colon R\to U^*$ are homomorphisms of
$\fs_0$-modules.

At least one of these homomorphisms is nonzero.
Indeed, otherwise we would have $\tau(y)=0$ and
$\mu(B_yw)=0$ for all $y\in R$, $\mu\in E^*$ and
$w\in U^*$. This would imply $B_y=0$, and hence
$L_y=0$ by \eqref{eq:blocks}. By
\eqref{eq:identity}, we would then obtain
$y=L_yv+\tau(y)=0$ for every $y\in R$, contradicting
$R\neq 0$. Since $R$, $U$ and $U^*$ are irreducible,
any nonzero homomorphism between them is an
isomorphism. As $U^*\simeq U$, we conclude that
$R\simeq U$ as $\fs_0$-modules.

Fix an isomorphism $a\mapsto r_a$ from $U$ onto $R$.
Since every $\fs_0$-equivariant endomorphism of $U$
is a scalar, there exist $c,d\in\RR$ such that
$\Phi_1(r_a)=ca$ and $\Phi_2(r_a)=dJ(a)$.
Indeed, the map $a\mapsto J^{-1}\Phi_2(r_a)$ is an
$\fs_0$-equivariant endomorphism of $U$ and hence
equals $d\,\mathrm{Id}_U$.

Similarly, for each $\mu\in E^*$, there exists
$c_\mu\in\RR$ such that $\Phi_\mu(r_a)=c_\mu a$.
The map $\mu\mapsto c_\mu$ is linear, so there is
a unique $q\in E$ such that $c_\mu=\mu(q)$ for all
$\mu\in E^*$. Consequently,
\[
\mu(B_{r_a}w)
=w(\Phi_\mu(r_a))
=c_\mu w(a)
=\mu(w(a)q).
\]
Since this holds for every $\mu\in E^*$, we obtain
$B_{r_a}w=w(a)q$. Furthermore,
$w(B_{r_a}^\top e)=\ip{B_{r_a}w}{e}
=w(a)\ip{q}{e}$, and hence
$B_{r_a}^\top e=\ip{q}{e}a$. Substituting these
identities into \eqref{eq:blocks} gives
\eqref{eq:ra}, as claimed.

\subsection*{Step 3: The radical commutes with $\fs_0$}

We now show that a submodule $R$ as in Step~2 cannot
exist. Suppose otherwise. By \eqref{eq:identity}
and \eqref{eq:ra}, we have
\begin{equation}\label{eq:ravector}
\begin{aligned}
r_a&=L_{r_a}v+\tau(r_a)=\bigl((c-\ip{q}{e_0})a,w_0(a)q,dJ(a)\bigr)
\quad \text{ for all }a\in U.
\end{aligned}
\end{equation}

Choose $a,b\in U$ such that $\omega(a,b)=1$ and
put $z=[r_a,r_b]\in\fr$. By \eqref{eq:LC},
\eqref{eq:ra} and \eqref{eq:ravector}, we obtain
\begin{equation}\label{eq:z}
\begin{aligned}
z&=L_{r_a}r_b-L_{r_b}r_a=\bigl(\ip{q}{q}(w_0(a)b-w_0(b)a),-2dq,0\bigr).
\end{aligned}
\end{equation}
The map $(a',b')\mapsto[r_{a'},r_{b'}]$ is bilinear
and alternating on the two-dimensional space $U$,
and hence $[r_{a'},r_{b'}]=\omega(a',b')z$.
Since $a\mapsto r_a$ is an isomorphism of
$\fs_0$-modules, we have $[x,r_a]=r_{P_xa}$ for
$x\in\fs_0$. The Jacobi identity therefore gives
\[
\begin{aligned}
[x,z]
&=[r_{P_xa},r_b]+[r_a,r_{P_xb}]=\bigl(\omega(P_xa,b)+\omega(a,P_xb)\bigr)z=0.
\end{aligned}
\]
Thus $z$ is centralized by $\fs_0$. On the other
hand, since $R$ is a nontrivial irreducible
$\fs_0$-module, its subspace of invariant vectors
is zero.

By \eqref{eq:ravector} and \eqref{eq:z}, we have
$R+\RR z\subseteq F\oplus\RR q$. Consider the linear map
$\Psi\colon F\oplus\RR q\to\RR\oplus\RR q$ defined by
$\Psi(y)=(\ip{y}{v_F},y_E)$, where $y_E$ denotes the
component of $y$ in $E$.

By \eqref{eq:s0position}, its kernel is
$F\cap v_F^\perp=\fs_0$. Since $R+\RR z\subseteq\fr$
and $\fs_0\cap\fr=0$, the restriction of $\Psi$
to $R+\RR z$ is injective. Consequently,
\[
2=\dim R\leq\dim(R+\RR z)
\leq\dim(\RR\oplus\RR q)\leq 2.
\]
All these inequalities are therefore equalities.
In particular, $q\neq 0$ and $z\in R$. Since $z$
is centralized by $\fs_0$ and $R$ contains no
nonzero invariant vector, we obtain $z=0$.

It follows from \eqref{eq:z} that $dq=0$, and
hence $d=0$. Thus \eqref{eq:ravector} yields
\[
\Psi(r_a)=w_0(a)
\bigl(c-\ip{q}{e_0},q\bigr)
\quad \text{ for all } a\in U.
\]
The image of $R$ under $\Psi$ is therefore contained
in a subspace of dimension at most one, contradicting
the injectivity of $\Psi|_R$ and the fact that
$\dim R=2$.

We conclude that $\fr$ contains no nontrivial
irreducible $\fs_0$-submodule. By Weyl's complete
reducibility theorem, $\fr$ is a direct sum of
trivial $\fs_0$-modules, and hence
$[\fs_0,\fr]=0$. Moreover, since $\fs_0$ is an
ideal of $\fs$ and $\fg=\fs\ltimes\fr$, we have
$[\fg,\fs_0]=[\fs,\fs_0]+[\fr,\fs_0]\subseteq\fs_0$.
Thus $\fs_0$ is a nonzero semisimple ideal of $\fg$,
contradicting Proposition~\ref{prop:ideal}.
This completes the proof of Proposition~\ref{prop:plane}.

\section{Proof of Theorems \ref{thm:structure} and \ref{thm:main}}\label{sec:proofs}
\begin{proof}[Proof of Theorem~\ref{thm:structure}]
Part~\ref{it:ideal} follows from Proposition~\ref{prop:ideal}.

\ref{it:trivial} Suppose that $\fs\neq 0$ acts trivially on
the invariant totally isotropic subspace $U$ of maximal
dimension $k$. By Proposition~\ref{prop:trivial}(d),
the subspace $T$ must be degenerate. It follows from
Proposition~\ref{prop:trivial}(c) that $k\geq 1$ and that
$E\cong U^\perp/U$ contains a totally isotropic plane.
Since, by Lemma~\ref{lem:witt}, the signature of $E$ is
$(p-k,n-p-k)$, we obtain $\min(p,n-p)-k\geq 2$.

\ref{it:plane} The first assertions follow from
Proposition~\ref{prop:plane}. By the same proposition,
$\fs_0\cong\slie_2(\RR)$ acts nontrivially on
$E\cong U^\perp/U$, which has signature $(p-2,n-p-2)$.
Since $\fs_0$ is simple and $A(\fs_0)\neq 0$, the
restriction $A|_{\fs_0}\colon\fs_0\to\so(E)$ is injective.
Thus $A(\fs_0)$ is a subalgebra of $\so(E)$ isomorphic
to $\slie_2(\RR)$.

Suppose that $E$ is definite. Then the symmetric
bilinear form $\nu(X,Y)=\tr(XY)$ on $\so(E)$ is invariant
and negative definite. Its restriction to $A(\fs_0)$
therefore induces a negative definite invariant
symmetric bilinear form, still denoted by $\nu$, on
$\slie_2(\RR)$. However, choosing $h,e\in\slie_2(\RR)$
with $e\neq 0$ and $[h,e]=2e$, we obtain by invariance
\[
2\nu(e,e)=\nu([h,e],e)
=-\nu(e,[h,e])=-2\nu(e,e).
\]
Hence $\nu(e,e)=0$, contradicting the negative
definiteness of $\nu$. Consequently, $E$ is indefinite,
so $p-2\geq 1$ and $n-p-2\geq 1$, or equivalently,
$\min(p,n-p)\geq 3$.
\end{proof}




\begin{proof}[Proof of Theorem~\ref{thm:main}]
Suppose that $\min(p,n-p)\leq 2$ and that $\fg$ is not
solvable. Let $\fs$ be a nonzero Levi subalgebra of $\fg$
and let $U$ be an invariant totally isotropic subspace
of maximal dimension $k$. By Lemma~\ref{lem:witt}, we
have $k\leq\min(p,n-p)\leq 2$.

If $P(\fs)=0$, then Theorem~\ref{thm:structure}\ref{it:trivial}
yields $1\leq k\leq\min(p,n-p)-2\leq 0$, a contradiction.
If $P(\fs)\neq 0$, then $k=2$, since a semisimple Lie
algebra has no nontrivial one-dimensional representation.
By Theorem~\ref{thm:structure}\ref{it:plane}, we obtain
$\min(p,n-p)\geq 3$, again a contradiction.
Therefore, $\fg$ is solvable.
\end{proof}

\begin{remark}\label{rem:indexthree}
Suppose that $\min(p,n-p)=3$ and that $\fg$ is
non-solvable. Let $\fs$ be a Levi subalgebra of $\fg$
and let $U$ be an invariant totally isotropic subspace
of maximal dimension $k$. By Theorem~\ref{thm:structure},
exactly one of the following cases occurs:
\begin{enumerate}[label=\textup{(\roman*)}]
\item $k=1$ and $\fs$ acts trivially on $U$;
\item $k=2$ and $\fs$ acts on $U$ through a simple
ideal $\fs_0\cong\slie_2(\RR)$, which also acts
nontrivially on the Lorentzian space $U^\perp/U$;
\item $k=3$ and $\fs$ acts nontrivially on $U$.
\end{enumerate}
The Lie algebra $\fg_7$ constructed in
Theorem~\ref{thm:example} is of type~\textup{(ii)}
(see Remark~\ref{rem:position}). Whether cases
\textup{(i)} and \textup{(iii)} can occur remains open.
\end{remark}

\begin{remark}
The preceding proofs clarify the role of the index of
the metric. In Proposition~\ref{prop:trivial}, the
restriction on the index is used only to ensure the
nondegeneracy of $T$, whereas in
Theorem~\ref{thm:structure}\ref{it:plane}, the obstruction
comes from the fact that $\slie_2(\RR)$ admits no
nontrivial orthogonal representation on a definite
vector space. Propositions~\ref{prop:ideal},
\ref{prop:trivial} and \ref{prop:plane} themselves
are valid in arbitrary signature.
\end{remark}


\section{A non-solvable example of index three}\label{sec:example}
\subsection{Flat metrics from affine representations}
By Lemma~\ref{lem:affine}, a flat pseudo-Riemannian Lie algebra $\fg$ comes with a homomorphism from $\fg$ into the Lie algebra of infinitesimal affine isometries of a vector space of dimension $\dim\fg$ with a nondegenerate symmetric bilinear form, for which the orbit map at some point is bijective. The converse is also true.

\begin{lemma}\label{lem:etale}
Let $\fg$ be a real Lie algebra of dimension $n$, let $(V,\ip{\cdot}{\cdot})$ be a real vector space of dimension $n$ with a nondegenerate symmetric bilinear form, and let $\rho=(\lambda,t)\colon\fg\to\so(V)\ltimes V$ be a homomorphism of Lie algebras. Suppose that for some $v\in V$ the linear map
\[
\theta\colon\fg\to V,\qquad\theta(x)=\lambda(x)v+t(x),
\]
is bijective. Then $\ip{x}{y}_\theta:=\ip{\theta(x)}{\theta(y)}$ is a flat pseudo-Riemannian metric on $\fg$ of the same signature as $V$, with Levi-Civita product $x\cdot y=\theta^{-1}\bigl(\lambda(x)\theta(y)\bigr)$.
\end{lemma}

\begin{proof}
Put $L_x=\theta^{-1}\lambda(x)\theta$. Then $x\mapsto L_x$ is a representation of $\fg$ on $\fg$ by endomorphisms which are skew-symmetric for $\ip{\cdot}{\cdot}_\theta$. Since $\rho$ is a homomorphism for the bracket \eqref{eq:affbracket}, we have $\lambda([x,y])=[\lambda(x),\lambda(y)]$ and $t([x,y])=\lambda(x)t(y)-\lambda(y)t(x)$, hence
\[
\theta([x,y])=[\lambda(x),\lambda(y)]v+\lambda(x)t(y)-\lambda(y)t(x)=\lambda(x)\theta(y)-\lambda(y)\theta(x),
\]
that is, $[x,y]=L_xy-L_yx$. Thus the product $x\cdot y=L_xy$ satisfies \eqref{eq:LC}, so it is the Levi-Civita product of $\ip{\cdot}{\cdot}_\theta$, and it satisfies \eqref{eq:flat}.
\end{proof}

\subsection{Notation}
Let $\omega$ be the standard symplectic form on $\RR^2$, $\omega(a,b)=\det(a\,|\,b)=a_1b_2-a_2b_1$. For $A\in\gl_2(\RR)$ and $a,b\in\RR^2$ we define
\[
A\sh=A-\mathrm{tr}(A)\cdot 1_{2\times 2}\in\gl_2(\RR),\qquad a\sta b\in\gl_2(\RR),\quad (a\sta b)\,u=\omega(b,u)\,a+\omega(a,u)\,b .
\]

\begin{lemma}\label{lem:identities}
Let $A\in\gl_2(\RR)$, $c\in\slie_2(\RR)$ and $a,b,u\in\RR^2$.
\begin{enumerate}[label=\textup{(\roman*)}]
\item $\omega(Aa,b)=-\omega(a,A\sh b)$, and $A\mapsto A\sh$ is a homomorphism of Lie algebras.
\item $a\sta b=b\sta a$ lies in $\slie_2(\RR)$, and $\tfrac12\tr\bigl(c\,(a\sta b)\bigr)=\omega(b,ca)$.
\item $[A,a\sta b]=(Aa)\sta b+a\sta(A\sh b)$.
\item $(a\sta u)\,b-(b\sta u)\,a=3\,\omega(a,b)\,u$.
\end{enumerate}
\end{lemma}

\begin{proof}
(i) The form $(a,b)\mapsto\omega(Aa,b)+\omega(a,Ab)$ is alternating, hence a multiple of $\omega$, and evaluating at the standard basis we see that it equals $\tr(A)\,\omega$. This is the first assertion. The second holds because $[A\sh,B\sh]=[A,B]=[A,B]\sh$.

(ii) The endomorphism $u\mapsto\omega(b,u)\,a$ has trace $\omega(b,a)$, so $\tr(a\sta b)=\omega(b,a)+\omega(a,b)=0$, and $\tr(c\,(a\sta b))=\omega(b,ca)+\omega(a,cb)$. By (i), applied to $c=c\sh$, we have $\omega(a,cb)=-\omega(ca,b)=\omega(b,ca)$.

(iii) By (i), $\omega(b,Au)=-\omega(A\sh b,u)$ and $\omega(a,Au)=-\omega(A\sh a,u)$. Hence
\[
[A,a\sta b]\,u=\omega(b,u)\,Aa+\omega(a,u)\,Ab+\omega(A\sh b,u)\,a+\omega(A\sh a,u)\,b ,
\]
while
\[
\bigl((Aa)\sta b+a\sta(A\sh b)\bigr)u=\omega(b,u)\,Aa+\omega(Aa,u)\,b+\omega(A\sh b,u)\,a+\omega(a,u)\,A\sh b .
\]
The difference is $\omega(a,u)(A-A\sh)b-\omega((A-A\sh)a,u)\,b=\tr(A)\,\omega(a,u)\,b-\tr(A)\,\omega(a,u)\,b=0$.

(iv) We have $(a\sta u)\,b-(b\sta u)\,a=\omega(u,b)\,a-\omega(u,a)\,b+2\,\omega(a,b)\,u$. Since every alternating trilinear map on $\RR^2$ vanishes, $\omega(a,b)\,u+\omega(b,u)\,a+\omega(u,a)\,b=0$, that is, $\omega(u,b)\,a-\omega(u,a)\,b=\omega(a,b)\,u$. This proves (iv).
\end{proof}

\subsection{The Lie algebra $\fg_7$ and its affine representation}
Let $\fg_7$ be the vector space $\gl_2(\RR)\times\RR^2\times\RR$ with the bracket \eqref{eq:bracket7}. It is the semidirect product of $\gl_2(\RR)$ with the Heisenberg algebra $\heis=\RR^2\oplus\RR$, whose bracket is $[(a,s),(b,s')]=(0,\omega(a,b))$, where $A\in\gl_2(\RR)$ acts on $\heis$ by the derivation $(a,s)\mapsto(Aa,\tr(A)s)$; this is a derivation by the identity $\omega(Aa,b)+\omega(a,Ab)=\tr(A)\,\omega(a,b)$. For $A\in\gl_2(\RR)$, $a\in\RR^2$ we write
\[
A=(A,0,0),\qquad r_a=(0,a,0),\qquad z=(0,0,1),
\]
so that the nonzero brackets between these elements are
\begin{equation}\label{eq:g7brackets}
[A,B]=AB-BA,\qquad [A,r_a]=r_{Aa},\qquad [A,z]=\tr(A)\,z,\qquad [r_a,r_b]=\omega(a,b)\,z .
\end{equation}

Let $V=\RR^2\times\slie_2(\RR)\times\RR^2$, with elements written as $(u_1,c,u_2)$, and with the quadratic form
\begin{equation}\label{eq:Vform}
\ip{(u_1,c,u_2)}{(u_1,c,u_2)}=2\,\omega(u_1,u_2)-\det c ,
\end{equation}
whose polar form is $\ip{(u_1,c,u_2)}{(u_1',c',u_2')}=\omega(u_1,u_2')+\omega(u_1',u_2)+\tfrac12\tr(cc')$. The form $2\omega(u_1,u_2)$ on $\RR^2\times\RR^2$ has signature $(2,2)$, and $-\det c=\gamma^2+\alpha\beta$ for $c=\bigl(\begin{smallmatrix}\gamma&\alpha\\ \beta&-\gamma\end{smallmatrix}\bigr)$ has signature $(1,2)$. Hence $V$ has signature $(3,4)$.

For $X=(A,a,s)\in\fg_7$ we define an endomorphism $\lambda(X)$ of $V$ and a vector $t(X)\in V$ by
\begin{equation}\label{eq:rho7}
\lambda(X)(u_1,c,u_2)=\bigl(Au_1+ca-3s\,u_2,\ [A,c]+a\sta u_2,\ A\sh u_2\bigr),\qquad t(X)=(a,0,0).
\end{equation}

\begin{proposition}\label{prop:rho7}
The map $\rho=(\lambda,t)$ is a homomorphism of Lie algebras $\fg_7\to\so(V)\ltimes V$. For $v_0=(0,E_{21},e_1)$, where $E_{21}=\bigl(\begin{smallmatrix}0&0\\1&0\end{smallmatrix}\bigr)$ and $e_1=\bigl(\begin{smallmatrix}1\\0\end{smallmatrix}\bigr)$, the map $\theta\colon\fg_7\to V$, $\theta(X)=\lambda(X)v_0+t(X)$, is bijective.
\end{proposition}

\begin{proof}
\emph{Skew-symmetry.} Let $v=(u_1,c,u_2)$. By the formula for the polar form,
\[
\ip{\lambda(X)v}{v}=\omega(Au_1+ca-3s\,u_2,u_2)+\omega(u_1,A\sh u_2)+\tfrac12\tr\bigl(([A,c]+a\sta u_2)\,c\bigr).
\]
Here $\omega(Au_1,u_2)+\omega(u_1,A\sh u_2)=0$ by Lemma~\ref{lem:identities}(i), $\omega(u_2,u_2)=0$, $\tr([A,c]c)=0$, and $\omega(ca,u_2)+\tfrac12\tr\bigl(c\,(a\sta u_2)\bigr)=\omega(ca,u_2)+\omega(u_2,ca)=0$ by Lemma~\ref{lem:identities}(ii). Hence $\ip{\lambda(X)v}{v}=0$ for all $v$, i.e.\ $\lambda(X)\in\so(V)$.

\emph{Homomorphism property.} By linearity it suffices to verify $[\rho(X),\rho(Y)]=\rho([X,Y])$ for $X,Y$ among the elements $A$, $r_a$, $z$. By \eqref{eq:rho7},
\begin{align*}
\lambda(A)(u_1,c,u_2)&=(Au_1,\,[A,c],\,A\sh u_2),\\
\lambda(r_a)(u_1,c,u_2)&=(ca,\,a\sta u_2,\,0),\\
\lambda(z)(u_1,c,u_2)&=(-3u_2,\,0,\,0),
\end{align*}
and $t(A)=0$, $t(r_a)=(a,0,0)$, $t(z)=0$. We go through the brackets \eqref{eq:g7brackets}, using \eqref{eq:affbracket}.
\begin{itemize}[leftmargin=2em]
\item $[\lambda(A),\lambda(B)]=\lambda([A,B])$ because $u\mapsto Au$, $c\mapsto[A,c]$ and $u\mapsto A\sh u$ are representations of $\gl_2(\RR)$, by Lemma~\ref{lem:identities}(i); the translation parts vanish.
\item By Lemma~\ref{lem:identities}(iii),
\begin{align*}
[\lambda(A),\lambda(r_a)](u_1,c,u_2)&=\bigl(Aca-[A,c]a,\ [A,a\sta u_2]-a\sta(A\sh u_2),\ 0\bigr)\\
&=\bigl(cAa,\ (Aa)\sta u_2,\ 0\bigr)=\lambda(r_{Aa})(u_1,c,u_2),
\end{align*}
and $\lambda(A)t(r_a)-\lambda(r_a)t(A)=(Aa,0,0)=t(r_{Aa})$.
\item $[\lambda(A),\lambda(z)](u_1,c,u_2)=(-3Au_2+3A\sh u_2,0,0)=\tr(A)\,\lambda(z)(u_1,c,u_2)$, and the translation parts vanish.
\item Since $\lambda(r_a)\lambda(r_b)(u_1,c,u_2)=\lambda(r_a)(cb,\,b\sta u_2,\,0)=((b\sta u_2)\,a,0,0)$, Lemma~\ref{lem:identities}(iv) gives
\begin{align*}
[\lambda(r_a),\lambda(r_b)](u_1,c,u_2)&=\bigl((b\sta u_2)\,a-(a\sta u_2)\,b,\,0,\,0\bigr)\\
&=(-3\,\omega(a,b)\,u_2,\,0,\,0)=\omega(a,b)\,\lambda(z)(u_1,c,u_2),
\end{align*}
and $\lambda(r_a)t(r_b)-\lambda(r_b)t(r_a)=\lambda(r_a)(b,0,0)-\lambda(r_b)(a,0,0)=0$.
\item $\lambda(r_a)\lambda(z)=0=\lambda(z)\lambda(r_a)$, and $\lambda(r_a)t(z)-\lambda(z)t(r_a)=-\lambda(z)(a,0,0)=0$.
\end{itemize}
In all remaining cases both sides vanish.

\emph{Bijectivity of $\theta$.} For $X=(A,a,s)$ a direct computation gives
\begin{equation}\label{eq:theta7}
\theta(X)=\Bigl(\begin{pmatrix}a_1-3s\\ a_1+a_2\end{pmatrix},\ \begin{pmatrix}A_{12}-a_2&2a_1\\ A_{22}-A_{11}&a_2-A_{12}\end{pmatrix},\ \begin{pmatrix}-A_{22}\\ A_{21}\end{pmatrix}\Bigr),
\end{equation}
because $E_{21}a=\bigl(\begin{smallmatrix}0\\a_1\end{smallmatrix}\bigr)$, $[A,E_{21}]=\bigl(\begin{smallmatrix}A_{12}&0\\ A_{22}-A_{11}&-A_{12}\end{smallmatrix}\bigr)$, $a\sta e_1=\bigl(\begin{smallmatrix}-a_2&2a_1\\ 0&a_2\end{smallmatrix}\bigr)$ and $A\sh e_1=\bigl(\begin{smallmatrix}-A_{22}\\ A_{21}\end{smallmatrix}\bigr)$. If $\theta(X)=0$, then $A_{21}=A_{22}=0$ by the third component, $a_1=0$, $A_{11}=A_{22}=0$ and $A_{12}=a_2$ by the second, and $s=0$, $a_2=0$ by the first. Hence $X=0$, and $\theta$ is bijective because $\dim\fg_7=\dim V$.
\end{proof}

\begin{proof}[Proof of Theorem~\ref{thm:example}]
By Proposition~\ref{prop:rho7} and Lemma~\ref{lem:etale}, the form $\ip{X}{Y}=\ip{\theta(X)}{\theta(Y)}$ is a flat pseudo-Riemannian metric on $\fg_7$ of signature $(3,4)$. By \eqref{eq:Vform} and \eqref{eq:theta7},
\[
\ip{X}{X}=2\bigl((a_1-3s)A_{21}+(a_1+a_2)A_{22}\bigr)+(A_{12}-a_2)^2+2a_1(A_{22}-A_{11}),
\]
which is \eqref{eq:q7}. The Lie algebra $\fg_7$ contains $\slie_2(\RR)$, so it is not solvable. It is not unimodular: the element $(1,0,0)$, where $1$ denotes the identity matrix, acts trivially on $\gl_2(\RR)$, as the identity on $\RR^2$ and by multiplication by $2$ on the centre of $\heis$, so $\tr\ad_{(1,0,0)}=4$.
\end{proof}

\begin{proof}[Proof of Corollary~\ref{cor:baues}]
The first assertion follows from Theorem~\ref{thm:main}.
For any nonnegative integers $s$ and $r$, let $\RR^{s,r}$
denote the abelian Lie algebra $\RR^{s+r}$ endowed with
its standard metric of signature $(s,r)$. The trivial
central extension $\fg_{s,r}=\fg_7\oplus\RR^{s,r}$,
endowed with the orthogonal direct sum metric, is
clearly a non-solvable flat pseudo-Riemannian Lie
algebra of signature $(3+s,4+r)$.

Now, let $n\geq 7$ and $\min(p,n-p)\geq 3$.
Up to replacing the metric by its opposite, we may
assume that $p\leq n-p$. Taking $s=p-3$ and
$r=n-p-4$, we obtain a non-solvable flat
pseudo-Riemannian Lie algebra of dimension $n$
and signature $(p,n-p)$.
\end{proof}

\subsection{Remarks on the example}
\begin{remark}[Position with respect to
Theorem~\ref{thm:structure}]\label{rem:position}
Identify $\fg_7$ with $V$ via $\theta$, so that
$L_X=\lambda(X)$. By \eqref{eq:rho7}, the plane
$U=\{(u_1,0,0)\}$ is invariant and totally isotropic,
$U^\perp=\{(u_1,c,0)\}$, and the quotient $U^\perp/U$
is isometric to $\slie_2(\RR)$ endowed with the
Lorentzian form $-\det$, on which $A\in\gl_2(\RR)$
acts by $c\mapsto[A,c]$. The Levi subalgebra
$\slie_2(\RR)\subset\gl_2(\RR)$ acts on $U$ by the
standard representation and on $U^\perp/U$ by the
adjoint representation.

We claim that $U$ has maximal dimension among the
invariant totally isotropic subspaces of $V$.
Indeed, as an $\slie_2(\RR)$-module, $V$ decomposes as
$V=S\oplus F$, where $S=\{0\}\times\slie_2(\RR)\times\{0\}$
is the adjoint module and $F=\RR^2\times\{0\}\times\RR^2$
is the direct sum of two copies of the standard module.
Since the adjoint and standard modules are irreducible
and nonisomorphic, complete reducibility and Schur's
lemma imply that every $\slie_2(\RR)$-submodule $W$
of $V$ decomposes as
\[
W=(W\cap S)\oplus(W\cap F).
\]
If, moreover, $W$ is totally isotropic, then
$W\cap S=0$, since $S$ is irreducible and nondegenerate.
Thus $W\subseteq F$. As $F$ has signature $(2,2)$,
we obtain $\dim W\leq 2$, proving the maximality of $U$.

Consequently, $\fg_7$ is of type~\textup{(ii)} in
Remark~\ref{rem:indexthree}. This example shows that
the bound on the index in Theorem~\ref{thm:main}
is optimal and that the lower bound on the index
in Theorem~\ref{thm:structure}\ref{it:plane} is attained.
\end{remark}

\section{Dimension at most six}\label{sec:dim6}

In this section, we prove Proposition~\ref{prop:dim6}.
Recall that every unimodular flat pseudo-Riemannian
Lie algebra is solvable. Indeed, by a theorem of
Aubert and Medina~\cite{AM}, unimodularity implies
geodesic completeness, and the solvability then
follows from a theorem of Auslander~\cite{Au} on
simply transitive groups of affine transformations.
Therefore, in studying non-solvable flat
pseudo-Riemannian Lie algebras, we may restrict
ourselves to the non-unimodular case.


We denote by $\affl(2,\RR)=\gl_2(\RR)\ltimes\RR^2$
the Lie algebra of the affine group of the plane.


\begin{lemma}\label{lem:classification6}
Let $\mathfrak g$ be a non-solvable, non-unimodular
real Lie algebra of dimension six with no nonzero
semisimple ideal. Then
$\mathfrak g \cong \mathfrak{aff}(2,\mathbb R)$.
\end{lemma}


\begin{proof}
Let $\fg=\fs\ltimes\fr$ be a Levi decomposition.
Since $\fg$ is neither solvable nor semisimple, we have
$\fs\neq 0$ and $\fr\neq 0$. As every nonzero semisimple
real Lie algebra has dimension three or at least six,
we obtain $\dim\fs=\dim\fr=3$. Moreover,
$[\fs,\fr]\neq 0$, since otherwise $\fs$ would be a
nonzero semisimple ideal of $\fg$.

Thus $\fr$ is a nontrivial three-dimensional
$\fs$-module. By complete reducibility, and since a
three-dimensional simple real Lie algebra admits a
nontrivial two-dimensional real representation only
if it is isomorphic to $\slie_2(\RR)$, there are two
possibilities: either $\fr$ is irreducible, or
$\fs\cong\slie_2(\RR)$ and $\fr=R\oplus\RR\zeta$,
where $R$ is isomorphic to the standard module
$S=\RR^2$ and $[\fs,\zeta]=0$.

In the first case, since $\fr$ is solvable,
$[\fr,\fr]$ is a proper $\fs$-submodule of $\fr$.
By irreducibility, we obtain $[\fr,\fr]=0$.
Consequently, $\ad_y^2=0$ for every $y\in\fr$.
Moreover, $\tr\ad_x=0$ for every $x\in\fs$,
since $\fs=[\fs,\fs]$. Thus $\fg$ is unimodular,
contrary to our assumption.

In the second case, $\ad_\zeta|_{\fr}$ commutes with
$\ad(\fs)|_{\fr}$ and therefore preserves $R$.
Since $R$ is isomorphic to the standard
$\slie_2(\RR)$-module, there exists $\chi\in\RR$
such that $\ad_\zeta|_R=\chi\,\mathrm{Id}_R$.

Fix an isomorphism of $\fs$-modules $S\to R$,
$a\mapsto r_a$, and a nonzero alternating bilinear
form $\omega$ on $S$. Since the bracket induces an
$\fs$-equivariant linear map $\Lambda^2R\to\fr$ and
$\Lambda^2R$ is a trivial $\fs$-module, we have
$[R,R]\subseteq\RR\zeta$. Hence there exists
$\kappa\in\RR$ such that
\[
[\zeta,r_a]=\chi r_a,\qquad
[r_a,r_b]=\kappa\omega(a,b)\zeta
\qquad(a,b\in S).
\]
The Jacobi identity yields
\[
0=[\zeta,[r_a,r_b]]
=[[\zeta,r_a],r_b]+[r_a,[\zeta,r_b]]
=2\chi\kappa\omega(a,b)\zeta,
\]
and hence $\chi\kappa=0$.

If $\chi=0$, then $\zeta$ is central in $\fg$.
Moreover, for every $y\in R$, we have
$\ad_y(\fg)\subseteq R\oplus\RR\zeta$,
$\ad_y(R)\subseteq\RR\zeta$ and $\ad_y(\zeta)=0$.
Thus $\ad_y^3=0$. Together with $\fs=[\fs,\fs]$,
this implies that $\fg$ is unimodular, a contradiction.

Therefore $\chi\neq 0$ and $\kappa=0$. Replacing
$\zeta$ by $\chi^{-1}\zeta$, we obtain
$[\zeta,r_a]=r_a$ and $[r_a,r_b]=0$ for all $a,b\in S$.
Consequently,
\[
\fg\cong(\slie_2(\RR)\oplus\RR\zeta)\ltimes\RR^2
\cong\gl_2(\RR)\ltimes\RR^2=\affl(2,\RR),
\]
which completes the proof.
\end{proof}

To exclude $\affl(2,\RR)$, we first recall some standard
facts concerning the finite-dimensional real representations
of $\fs=\slie_2(\RR)$. Let $S=\RR^2$ be the standard
$\fs$-module, endowed with its invariant symplectic form
$\omega$, and put
$h=\bigl(\begin{smallmatrix}1&0\\0&-1\end{smallmatrix}\bigr)$.

For every integer $m\geq 1$, there exists, up to
isomorphism, a unique irreducible real $\fs$-module
$V_m$ of dimension $m$, namely the symmetric power
$V_m=\operatorname{Sym}^{m-1}(S)$. This module is
absolutely irreducible, and the eigenvalues of the
action of $h$ on $V_m$ are
\[
m-1,\ m-3,\ \ldots,\ 1-m.
\]
By Weyl's complete reducibility theorem, it follows
that the action of $h$ on any finite-dimensional
real $\fs$-module is diagonalizable over $\RR$,
with integral eigenvalues.

Moreover, the symplectic form $\omega$ on $S$ induces
a nondegenerate $\fs$-invariant bilinear form on
$V_m=\operatorname{Sym}^{m-1}(S)$. By absolute
irreducibility, this form is unique up to a nonzero
scalar multiple. It is symmetric when $m$ is odd
and alternating when $m$ is even. In particular,
$V_m$ admits a nondegenerate invariant symmetric
bilinear form if and only if $m$ is odd.


\begin{lemma}\label{lem:isotypicform}
Let $\fs\cong\slie_2(\RR)$ and let $V$ be a
finite-dimensional real $\fs$-module endowed with a
nondegenerate invariant symmetric bilinear form
$\ip{\cdot}{\cdot}$. For every $m\geq 1$, denote by
$V_m$ the irreducible $\fs$-module of dimension $m$,
by $V_{(m)}$ the corresponding isotypic component of
$V$, and put $M_m=\Hom_{\fs}(V_m,V)$, endowed with
the trivial $\fs$-action. Fix a nondegenerate invariant
bilinear form $\beta_m$ on $V_m$.

\begin{enumerate}[label=\textup{(\alph*)}]
\item The isotypic components of $V$ are mutually
orthogonal and nondegenerate.

\item The evaluation map
$\mathrm{ev}_m\colon V_m\otimes M_m\to V_{(m)}$,
defined by $\mathrm{ev}_m(a\otimes f)=f(a)$, is an
isomorphism of $\fs$-modules. Moreover, there exists
a unique nondegenerate bilinear form $\varepsilon_m$
on $M_m$ such that
\begin{equation}\label{eq:isotypicform}
\ip{f(a)}{f'(a')}
=\beta_m(a,a')\varepsilon_m(f,f')
\qquad(a,a'\in V_m,\ f,f'\in M_m).
\end{equation}

\item The form $\varepsilon_m$ is symmetric if $m$
is odd and alternating if $m$ is even. In particular,
if $m$ is even, then $\dim M_m$ is even.
\end{enumerate}
\end{lemma}

\begin{proof}
\textup{(a)} Let $W$ and $W'$ be two nonisomorphic
irreducible $\fs$-submodules of $V$. The invariance
of the scalar product implies that the linear map
$\phi\colon W\to(W')^*$ defined by
$\phi(w)=\ip{w}{\cdot}|_{W'}$ is a homomorphism
of $\fs$-modules. Indeed, for every $x\in\fs$,
$w\in W$ and $w'\in W'$, we have
\[
\phi(x\cdot w)(w')
=\ip{x\cdot w}{w'}
=-\ip{w}{x\cdot w'}
=(x\cdot\phi(w))(w').
\]
Since every irreducible $\fs$-module is self-dual,
$W$ and $(W')^*$ are nonisomorphic. By Schur's lemma,
we obtain $\phi=0$, and hence $W\perp W'$.

By complete reducibility, $V$ is the direct sum of
its isotypic components, which are therefore mutually
orthogonal. Moreover, any vector in $V_{(m)}$
orthogonal to $V_{(m)}$ is orthogonal to all the
isotypic components of $V$, hence to $V$ itself.
The nondegeneracy of $V$ thus implies that each
$V_{(m)}$ is nondegenerate.

\textup{(b)} For any $f\in M_m$, the irreducibility
of $V_m$ implies that either $f=0$ or $f$ is injective
and its image is isomorphic to $V_m$. Consequently,
$f(V_m)\subseteq V_{(m)}$, so the evaluation map
$\mathrm{ev}_m$ takes values in $V_{(m)}$.
Since $M_m$ carries the trivial $\fs$-action and
$f$ is $\fs$-equivariant, we have
\[
\mathrm{ev}_m(x\cdot(a\otimes f))
=f(x\cdot a)=x\cdot f(a)
=x\cdot\mathrm{ev}_m(a\otimes f).
\]
Thus $\mathrm{ev}_m$ is a homomorphism of $\fs$-modules.

By complete reducibility, write
$V_{(m)}=N_1\oplus\cdots\oplus N_k$, where each
$N_i$ is isomorphic to $V_m$. Fix isomorphisms of
$\fs$-modules $f_i\colon V_m\to N_i$, and denote by
$p_i\colon V_{(m)}\to N_i$ the corresponding projections.

We claim that $(f_1,\ldots,f_k)$ is a basis of $M_m$.
Indeed, for every $f\in M_m$, the map
$f_i^{-1}\circ p_i\circ f$ is an equivariant
endomorphism of $V_m$. Since $V_m$ is absolutely
irreducible, Schur's lemma gives
$\End_{\fs}(V_m)=\RR\,\mathrm{Id}_{V_m}$.
Thus there exist scalars $\lambda_i\in\RR$ such that
$p_i\circ f=\lambda_i f_i$, and consequently
$f=\sum_{i=1}^k\lambda_i f_i$. Moreover, the maps
$f_1,\ldots,f_k$ are linearly independent, since
their images lie in distinct summands of the direct
sum $V_{(m)}=N_1\oplus\cdots\oplus N_k$.
Hence $\dim M_m=k$.

Since the images of the maps $f_i$ span $V_{(m)}$,
the evaluation map is surjective. Furthermore,
\[
\dim(V_m\otimes M_m)=mk=\dim V_{(m)}.
\]
Therefore $\mathrm{ev}_m$ is an isomorphism of
$\fs$-modules.

Now, for $f,f'\in M_m$, consider the bilinear form
$B_{f,f'}$ on $V_m$ defined by
$B_{f,f'}(a,a')=\ip{f(a)}{f'(a')}$.
The equivariance of $f$ and $f'$, together with
the invariance of the scalar product on $V$, gives
\[
\begin{aligned}
B_{f,f'}(x\cdot a,a')+B_{f,f'}(a,x\cdot a')
&=\ip{x\cdot f(a)}{f'(a')}
  +\ip{f(a)}{x\cdot f'(a')}=0.
\end{aligned}
\]
Thus $B_{f,f'}$ is an invariant bilinear form on
$V_m$. Since every invariant bilinear form on $V_m$
is a scalar multiple of $\beta_m$, there exists a
unique scalar $\varepsilon_m(f,f')$ satisfying
\eqref{eq:isotypicform}. Fixing $a_0,a_0'\in V_m$
such that $\beta_m(a_0,a_0')\neq 0$, we have
\[
\varepsilon_m(f,f')
=\frac{\ip{f(a_0)}{f'(a_0')}}
       {\beta_m(a_0,a_0')},
\]
which shows that $\varepsilon_m$ is bilinear.

It remains to prove that $\varepsilon_m$ is
nondegenerate. Suppose that $f\in M_m$ satisfies
$\varepsilon_m(f,f')=0$ for all $f'\in M_m$.
By \eqref{eq:isotypicform}, we obtain
$\ip{f(a)}{f'(a')}=0$ for all $a,a'\in V_m$
and $f'\in M_m$. Since the vectors $f'(a')$
span $V_{(m)}$, it follows that
$f(a)\in V_{(m)}\cap V_{(m)}^\perp$ for every
$a\in V_m$. By \textup{(a)}, we obtain $f(a)=0$
for every $a\in V_m$, and hence $f=0$.
Therefore $\varepsilon_m$ is nondegenerate.

\textup{(c)} Set $\sigma_m=(-1)^{m-1}$, so that
$\beta_m(a',a)=\sigma_m\beta_m(a,a')$.
By the symmetry of the scalar product and
\eqref{eq:isotypicform}, we have
\[
\begin{aligned}
\beta_m(a,a')\varepsilon_m(f,f')
&=\ip{f(a)}{f'(a')}=\ip{f'(a')}{f(a)}=\sigma_m\beta_m(a,a')\varepsilon_m(f',f).
\end{aligned}
\]
Choosing $a,a'\in V_m$ with $\beta_m(a,a')\neq 0$,
we obtain
$\varepsilon_m(f,f')=\sigma_m\varepsilon_m(f',f)$.
Hence $\varepsilon_m$ is symmetric if $m$ is odd
and alternating if $m$ is even. In the latter
case, the nondegeneracy of $\varepsilon_m$ implies
that $\dim M_m$ is even.
\end{proof}

\begin{proposition}\label{lem:aff2}
Let $(\fg,\ip{\cdot}{\cdot})$ be a six-dimensional flat
pseudo-Riemannian Lie algebra with a Levi subalgebra
$\fs\cong\slie_2(\RR)$. Then the radical $\fr$ contains
no abelian $\ad(\fs)$-invariant subspace isomorphic to
the standard $\fs$-module $S$. In particular,
$\affl(2,\RR)$ admits no flat pseudo-Riemannian metric.
\end{proposition}

\begin{proof}
Suppose, to the contrary, that $\fr$ contains an
abelian $\fs$-submodule $R$ isomorphic to $S$, and
fix an isomorphism of $\fs$-modules $S\to R$,
$a\mapsto r_a$. By Lemma~\ref{lem:whitehead}, there
exists $v\in V$ such that $x=L_xv$ for all $x\in\fs$.
Set $\tau=\tau_v$ and regard $V$ as an $\fs$-module
via $L$. Identifying $\fs$ with $\slie_2(\RR)$,
we have $[x,r_a]=r_{xa}$ for $x\in\fs$ and $a\in S$.
By \eqref{eq:flat} and \eqref{eq:equiv},
\begin{equation}\label{eq:equiv6}
L_{r_{xa}}=[L_x,L_{r_a}],
\qquad
\tau(r_{xa})=L_x\tau(r_a).
\end{equation}
Thus the maps $a\mapsto L_{r_a}$ and
$a\mapsto\tau(r_a)$ are homomorphisms of
$\fs$-modules from $S$ to $\End(V)$ and to $V$,
respectively, where $\fs$ acts on $\End(V)$ by
$x\cdot\phi=[L_x,\phi]$. By \eqref{eq:identity},
these maps cannot both vanish at a nonzero
element of $S$.

\medskip
\noindent
\textbf{Claim 1.}
As an orthogonal $\fs$-module, $V$ decomposes as
$V=F\oplus E$, where $E$ is a two-dimensional trivial
module and $F=S\otimes M$, with $(M,\varepsilon)$
a symplectic plane on which $\fs$ acts trivially.
Moreover,
\begin{equation}\label{eq:form6}
\ip{a\otimes\mu}{b\otimes\nu}
=\omega(a,b)\varepsilon(\mu,\nu)
\quad \text{ for all } a,b\in S,\ \mu,\nu\in M.
\end{equation}
If $v_F$ denotes the component of $v$ in $F$, then
\begin{equation}\label{eq:spos6}
\fs=F\cap v_F^\perp.
\end{equation}

\smallskip
\noindent
\emph{Proof of Claim~1.}
Let $(e_1,e_2)$ be the standard basis of $S$ and
recall that $he_1=e_1$ and $he_2=-e_2$.
If $\phi=L_{r_{e_1}}\neq 0$, then
\eqref{eq:equiv6} gives $[L_h,\phi]=\phi$.
Since $L_h$ is diagonalizable with integral
eigenvalues, there exists an eigenvector $w$ of
$L_h$, with eigenvalue $\lambda$, such that
$\phi w\neq 0$. We have
$L_h(\phi w)=(\lambda+1)\phi w$, so $\lambda$ and
$\lambda+1$ are both eigenvalues of $L_h$, and one
of them is odd. If $L_{r_{e_1}}=0$, then
$\tau(r_{e_1})\neq 0$ and \eqref{eq:equiv6} gives
$L_h\tau(r_{e_1})=\tau(r_{e_1})$.
Thus, in either case, $L_h$ has an odd eigenvalue.

It follows from the description of the weights of
the irreducible $\fs$-modules that $V$ contains an
irreducible submodule $V_m$ of even dimension.
By Lemma~\ref{lem:isotypicform}, its multiplicity
$\dim M_m$ is even. Consequently,
$6=\dim V\geq m\dim M_m\geq 2m$, which forces $m=2$.
Since $\dim M_2$ is even and $2\dim M_2\leq 6$,
we obtain $\dim M_2=2$.

The isotypic component $F=V_{(2)}$ therefore has
dimension four, and its orthogonal complement
$E$ has dimension two. By the definition of $F$,
the latter contains no copy of $V_2$ and hence is
a trivial $\fs$-module. Putting $M=M_2$ and
identifying $F$ with $S\otimes M$ by
Lemma~\ref{lem:isotypicform}, we obtain
\eqref{eq:form6}, where $\varepsilon=\varepsilon_2$
is a nondegenerate alternating form on $M$.
In particular, $E$ is precisely the subspace of
$\fs$-invariant vectors of $V$.

Write $v=v_F+v_E$ according to the orthogonal
decomposition $V=F\oplus E$. For every $x\in\fs$,
we have $x=L_xv=L_xv_F\in F$ and, by the
skew-symmetry of $L_x$, $\ip{x}{v_F}=0$.
Hence $\fs\subseteq F\cap v_F^\perp$.
Since $\fs\neq 0$, we have $v_F\neq 0$, and the
nondegeneracy of $F$ gives
$\dim(F\cap v_F^\perp)=3=\dim\fs$.
This proves \eqref{eq:spos6} and completes the
proof of Claim~1.

\medskip
\noindent
\textbf{Claim 2.}
For $a\in S$, let $\iota_a\colon F\to M$ be the
linear map defined by $\iota_a(b\otimes\mu)=
\omega(a,b)\mu$. Then there exist a linear map
$Q\colon E\to M$ and a vector $\tau_0\in M$ such that
\begin{equation}\label{eq:N6}
\begin{aligned}
L_{r_a}e&=a\otimes Qe,\quad
L_{r_a}f=Q^*\iota_af,\quad
\tau(r_a)=a\otimes\tau_0,
\end{aligned}
\quad \text{ for all } a\in S,\ e\in E,\ f\in F,
\end{equation}
where $Q^*\colon M\to E$ is uniquely determined by
$\ip{Q^*\mu}{e}=\varepsilon(\mu,Qe)$.

\smallskip
\noindent
\emph{Proof of Claim~2.}
Write
$L_{r_a}=\left(\begin{smallmatrix}
\alpha_a&\beta_a\\
\gamma_a&\delta_a
\end{smallmatrix}\right)$
with respect to the decomposition $V=F\oplus E$,
where $\alpha_a\colon F\to F$,
$\beta_a\colon E\to F$, $\gamma_a\colon F\to E$
and $\delta_a\colon E\to E$ depend linearly on $a$.
Since $L_x$ acts as $x\otimes\mathrm{Id}_M$ on $F$
and trivially on $E$, the first identity in
\eqref{eq:equiv6} gives
\begin{equation}\label{eq:blocks6}
\begin{aligned}
\alpha_{xa}&=[x\otimes\mathrm{Id}_M,\alpha_a],
&
\beta_{xa}&=(x\otimes\mathrm{Id}_M)\beta_a,\\
\gamma_{xa}&=-\gamma_a(x\otimes\mathrm{Id}_M),
&
\delta_{xa}&=0.
\end{aligned}
\end{equation}

In particular, $a\mapsto\alpha_a$ and
$a\mapsto\delta_a$ are homomorphisms of
$\fs$-modules from $S$ to $\End(F)$ and $\End(E)$,
respectively. The action of $h$ on $\End(F)$ has
eigenvalues $0,\pm 2$, since its eigenvalues on
$F$ are $\pm 1$, whereas $\End(E)$ is a trivial
module. Since the eigenvalues of $h$ on $S$ are
$\pm 1$, both homomorphisms vanish. Thus
$\alpha_a=\delta_a=0$ for all $a\in S$.

For fixed $e\in E$, the map $a\mapsto\beta_ae$ is,
by \eqref{eq:blocks6}, a homomorphism of
$\fs$-modules from $S$ to $S\otimes M$.
Since $\End_{\fs}(S)=\RR\,\mathrm{Id}_S$ and
$\fs$ acts trivially on $M$, there exists a unique
vector $Qe\in M$ such that $\beta_ae=a\otimes Qe$
for all $a\in S$. The resulting map $Q\colon E\to M$
is linear.

Since $E$ is nondegenerate, there exists a unique
linear map $Q^*\colon M\to E$ satisfying
$\ip{Q^*\mu}{e}=\varepsilon(\mu,Qe)$.
By the skew-symmetry of $L_{r_a}$, for any
$f\in F$ and $e\in E$ we have
\[
\ip{\gamma_af}{e}
=-\ip{f}{a\otimes Qe}
=\varepsilon(\iota_af,Qe)
=\ip{Q^*\iota_af}{e},
\]
where the second equality follows from
\eqref{eq:form6} and the definition of $\iota_a$.
The nondegeneracy of $E$ therefore gives
$\gamma_af=Q^*\iota_af$.

Finally, by \eqref{eq:equiv6}, the map
$a\mapsto\tau(r_a)$ is a homomorphism of
$\fs$-modules from $S$ to $(S\otimes M)\oplus E$.
As $E$ is trivial, its component in $E$ vanishes.
Using again $\End_{\fs}(S)=\RR\,\mathrm{Id}_S$,
we obtain $\tau(r_a)=a\otimes\tau_0$ for some
$\tau_0\in M$. This establishes \eqref{eq:N6}
and completes the proof of Claim~2.

\medskip
\noindent
\textbf{Claim 3.}
We have $\operatorname{rank}Q\leq 1$, and there
exist $m_0\in M$, $q\in E$ and $\kappa\in\RR$
such that
\begin{equation}\label{eq:ra6}
r_a=\kappa\,a\otimes m_0
+\varepsilon(\iota_av_F,m_0)\,q
\quad \text{ for all }a\in S.
\end{equation}

\smallskip
\noindent
\emph{Proof of Claim~3.}
Since $R$ is abelian, \eqref{eq:flat} and
\eqref{eq:cocycle} yield $[L_{r_a},L_{r_b}]=0$
and $L_{r_a}\tau(r_b)=L_{r_b}\tau(r_a)$ for all
$a,b\in S$. Using \eqref{eq:N6}, we obtain
\[
\begin{aligned}
0=[L_{r_a},L_{r_b}]e
&=2\omega(a,b)Q^*Qe,\\
0=L_{r_a}\tau(r_b)-L_{r_b}\tau(r_a)
&=2\omega(a,b)Q^*\tau_0.
\end{aligned}
\]
Since $\omega$ is nondegenerate, it follows that
$Q^*Q=0$ and $Q^*\tau_0=0$. The first identity
implies that
$\varepsilon(Qe',Qe)=\ip{Q^*Qe'}{e}=0$
for all $e,e'\in E$. Thus $\operatorname{Im}Q$
is an isotropic subspace of the symplectic plane
$M$, and hence $\operatorname{rank}Q\leq 1$.

If $Q=0$, then \eqref{eq:identity} and
\eqref{eq:N6} yield $r_a=a\otimes\tau_0$, and
\eqref{eq:ra6} holds with $m_0=\tau_0$, $q=0$
and $\kappa=1$.

Suppose now that $Q\neq 0$. Since $Q$ has rank one
and $E$ is nondegenerate, there exist nonzero
vectors $m_0\in M$ and $q\in E$ such that
$Qe=\ip{q}{e}m_0$ for all $e\in E$.
By the definition of $Q^*$, we have
$Q^*\mu=\varepsilon(\mu,m_0)q$ for all $\mu\in M$.
Hence $Q^*\tau_0=0$ implies that
$\varepsilon(\tau_0,m_0)=0$. Since $M$ is a
symplectic plane and $m_0\neq 0$, we obtain
$\tau_0=\kappa_1m_0$ for some $\kappa_1\in\RR$.
By \eqref{eq:identity} and \eqref{eq:N6},
\[
\begin{aligned}
r_a
&=L_{r_a}v_E+L_{r_a}v_F+\tau(r_a)=(\ip{q}{v_E}+\kappa_1)a\otimes m_0
+\varepsilon(\iota_av_F,m_0)q.
\end{aligned}
\]
Thus \eqref{eq:ra6} holds with
$\kappa=\ip{q}{v_E}+\kappa_1$.
This completes the proof of Claim~3.

\medskip
\noindent
\emph{Completion of the proof.}
Since $S$ is two-dimensional, the linear form
$a\mapsto\varepsilon(\iota_av_F,m_0)$ has a
nonzero vector $a$ in its kernel. For this vector,
\eqref{eq:ra6} yields $r_a=\kappa a\otimes m_0\in F$
and $\ip{r_a}{v_F}
=\kappa\varepsilon(m_0,\iota_av_F)=0$.
Therefore, by \eqref{eq:spos6}, we have
$r_a\in F\cap v_F^\perp=\fs$. On the other hand,
$r_a\in R\subseteq\fr$, so that
$r_a\in\fs\cap\fr=0$. This contradicts the fact
that $a\mapsto r_a$ is an isomorphism and $a\neq 0$.

Finally, the radical of $\affl(2,\RR)$ contains
the abelian ideal $\RR^2$, which is isomorphic
to the standard module for its Levi subalgebra
$\slie_2(\RR)$. Hence $\affl(2,\RR)$ admits no
flat pseudo-Riemannian metric.
\end{proof}

\begin{proof}[Proof of Proposition~\ref{prop:dim6}]
Let $(\fg,\ip{\cdot}{\cdot})$ be a flat pseudo-Riemannian
Lie algebra of dimension $n\leq 6$ and signature
$(p,n-p)$. If $n\leq 5$, then $\min(p,n-p)\leq 2$,
and Theorem~\ref{thm:main} implies that $\fg$ is solvable.

Suppose now that $n=6$ and that $\fg$ is not solvable.
By the results of Aubert--Medina and Auslander recalled
at the beginning of this section (see \cite{AM,Au} and
\cite[Corollary~5.8]{Ba}), $\fg$ is non-unimodular.
Moreover, by Proposition~\ref{prop:ideal}, $\fg$ has
no nonzero semisimple ideal. Therefore, all the
hypotheses of Lemma~\ref{lem:classification6} are
satisfied, and hence $\fg\cong\affl(2,\RR)$.
However, Proposition~\ref{lem:aff2} asserts that
$\affl(2,\RR)$ admits no flat pseudo-Riemannian metric,
which is a contradiction. Consequently, $\fg$ is
solvable.
\end{proof}

\noindent \textbf{Data availability.} No datasets were generated or analyzed during the current study.

 \bigskip

\noindent \textbf{Conflicts of interest.} The authors declare no conflict of interest.

 \bigskip

\subsection*{Acknowledgements}
An AI assistant (Claude,
developed by Anthropic) was used to double-check some of the proofs and
computations, and to improve the presentation and the editing of the
manuscript. All mathematical statements were verified by the authors, who
take full responsibility for the content of the paper.

\end{document}